\documentclass[a4paper,12pt]{amsart}
\makeatletter
\def\@tocline#1#2#3#4#5#6#7{\relax
    \ifnum #1>\c@tocdepth % then omit
    \else
    \par \addpenalty\@secpenalty\addvspace{#2}%
    \begingroup \hyphenpenalty\@M
    \@ifempty{#4}{%
        \@tempdima\csname r@tocindent\number#1\endcsname\relax
    }{%
        \@tempdima#4\relax
    }%
    \parindent\z@ \leftskip#3\relax \advance\leftskip\@tempdima\relax
    \rightskip\@pnumwidth plus4em \parfillskip-\@pnumwidth
    #5\leavevmode\hskip-\@tempdima
    \ifcase #1
    \or\or \hskip 1em \or \hskip 2em \else \hskip 3em \fi%
    #6\nobreak\relax
    \dotfill\hbox to\@pnumwidth{\@tocpagenum{#7}}\par
    \nobreak
    \endgroup
    \fi}
\makeatother
\usepackage[margin=2cm]{geometry}
\usepackage{amssymb,amsmath,latexsym,amsthm,mathrsfs}
\usepackage{mathtools,booktabs,microtype}
\usepackage[american]{babel}
\usepackage{aliascnt}
\usepackage{resmes}
\usepackage{graphicx}
\usepackage{tikz}
\usetikzlibrary{calc}
\usepackage{enumerate}
\usepackage{comment}
\usepackage{aurical}
\usepackage{euscript}
\usepackage[hidelinks,pdfstartpage={}]{hyperref} %

\usepackage{xcolor}
\definecolor{dark_orange}{HTML}{CC6633}
\definecolor{dark_red}{RGB}{139, 26, 26}

\usepackage[autostyle,italian=guillemets]{csquotes}
\usepackage[
    backend=biber,
    style=alphabetic, %authoryear-icomp,
    backref=true,
]{biblatex}
\numberwithin{equation}{section}
\mathtoolsset{showonlyrefs=true}

\newtheorem{theorem}{Theorem}[section]
\newtheorem{lemma}[theorem]{Lemma}
\newtheorem{cor}[theorem]{Corollary}
\newtheorem{prop}[theorem]{Proposition}
\theoremstyle{definition}
\newtheorem{definition}[theorem]{Definition}
\newtheorem{rem}[theorem]{Remark}

\let\d\relax
\newcommand{\d}{\mathrm{d}}

\newcommand{\R}{\mathbb{R}}
\newcommand{\N}{\mathbb{N}}

\renewcommand{\S}{\mathbb{S}}

\newcommand{\haus}[1]{\mathcal{H}^{#1}}

\renewcommand{\P}{\mathcal{P}}

\newcommand{\J}{\mathcal{J}}
\newcommand{\TT}{\EuScript{T}}

\newcommand{\Per}{\operatorname{Per}}
\DeclareMathOperator*{\sgn}{sgn}

\renewcommand{\leq}{\leqslant}

\renewcommand{\geq}{\geqslant}

\renewcommand{\epsilon}{\varepsilon}
\allowdisplaybreaks

\title[Minimality of the Simons cone]{\large Minimality of the Simons cone \\
for radial non-local perimeters \\
via spherical area imbalance at every scale}

\author[S. Dipierro]{Serena Dipierro}
\address{
	Serena Dipierro,
	Department of Mathematics and Statistics, 
	The University of Western Australia, 
	35 Stirling Highway, Perth, WA 6009, Australia}
\email{serena.dipierro@uwa.edu.au}

\author[M. Novaga]{Matteo Novaga}
\address{
	Matteo Novaga,
	Dipartimento di Matematica,
	Universit\`a di Pisa,
	Largo Bruno Pontecorvo 5, 56126 Pisa, Italy}
\email{matteo.novaga@unipi.it}

\author[E. Valdinoci]{Enrico Valdinoci}
\address{
	Enrico Valdinoci,
	Department of Mathematics and Statistics, 
	The University of Western Australia, 
	35 Stirling Highway, Perth, WA 6009, Australia}
\email{enrico.valdinoci@uwa.edu.au}

\author[R. Villa]{Riccardo Villa}
\address{
	Riccardo Villa,
	Department of Mathematics and Statistics, 
	The University of Western Australia, 
	35 Stirling Highway, Perth, WA 6009, Australia}
\email{riccardo.villa@research.uwa.edu.au}

\begin{document}

    \begin{abstract}
        We prove that the Simons' Cone uniquely minimizes the non-local perimeter associated with any non-zero positive measure on the radii with finite truncated first moment, among competitors with the same exterior data.
        The main ingredient is a comparison on each sphere centered at a point of a non-zero level of the quartic function $|X|^4-|Y|^4$ in $\R^4\times\R^4$.
        For positive levels, the portion of the sphere lying above the level has strictly larger area than the portion lying below it.
        We obtain explicit lower bounds at every radius. When the radius equals the distance of the center from the origin, we show that the normalized imbalance satisfies $\frac{S(1,d)}{d}\to\frac{9}{128}$ as $d\searrow0$.
        We deduce a quadratic deficit estimate for every such measure and give a separate estimate for the fractional perimeter.
    \end{abstract}

    \maketitle

    \setcounter{tocdepth}{2}
    \tableofcontents

    % ————————————————————————————————————————
    % Introduction and main results
    % ————————————————————————————————————————

    \section{Introduction and main results}\label{sec::intro}

    Let us consider the so-called Simons' Cone
    \begin{equation*}
        C\coloneq\big\{(X,Y)\in\R^4\times\R^4 : |X|<|Y|\big\} \subset \R^8.
    \end{equation*}
    In the present work, we investigate the minimality of $C$ for radially symmetric perimeters. 
    % with radially symmetric interactions. In particular, we allow the interaction to be concentrated on a sphere of prescribed radius.

    To explain the geometric question underlying this problem, let us set
    \begin{equation*}
        \Phi(X,Y)\coloneq |X|^4-|Y|^4
        \qquad\text{and}\qquad
        E_t\coloneq\{\Phi<t\}.
    \end{equation*}
    In particular, we have that $C=E_0=\{\Phi<0\}$.
    
    As shown in~\cite{delpino2026minimality,novaga2026fractional} (see also~\cite{MR250205} for the classical case), the foliation by the boundaries $\partial E_t$ of the nested sets $E_t$, $t\in\R$, lends itself to a calibration argument establishing the minimality of $C$ for the $s$-perimeter.
    It is therefore natural to investigate whether the same foliation can be employed in our setting.
    
    To this end, we observe that, on the one hand, by symmetry, every sphere centered at a point of $\partial C$ is divided by $\partial C$ into two portions of equal area. Consequently, the non-local mean curvature of $C$ vanishes for every radially symmetric kernel for which it is defined.
    On the other hand, a strict imbalance of these areas with the same sign at every scale would yield a corresponding sign for the non-local mean curvature, independently of the choice of the kernel.
    
    Motivated by this observation, we prove that, for every $t>0$ and every $x_0\in\partial E_t$, we have
    \begin{equation} \label{eq::area_imbalance}
    	\haus{7}(E_t^c\cap\partial B_r(x_0)) > \haus{7}(E_t\cap\partial B_r(x_0)) ,
    \end{equation}
    for every $r>0$.
	\medskip
	
    The minimality of $C$ plays a central role in the regularity theory of area-minimizing hypersurfaces and in the Bernstein problem. In the classical setting, the boundary of a perimeter minimizer is regular in ambient dimension at most seven. The minimality of $C$ shows that this dimension bound is sharp. Indeed, $\partial C$ is smooth away from the origin and singular at the origin, since every blow-up there coincides with $\partial C$ itself.

    In 1968, Simons~\cite{MR233295} proved that a stable minimal hypercone in $\R^n$, smooth away from the origin, is a hyperplane if $n\leq7$, and showed that $\partial C$ is stable in $\R^8$. Stability means that the second variation is nonnegative under smooth perturbations supported away from the vertex. Minimality requires a comparison with every competitor having the same exterior data, including those that modify the cone near the vertex. In 1969, Bombieri, De Giorgi and Giusti~\cite{MR250205} proved this stronger property and used the cone to construct a nonaffine entire solution of the minimal surface equation in $\R^8$. Its graph in $\R^9$ provided a counterexample to the Bernstein conjecture. A later proof of the minimality of $C$ by De Philippis and Paolini~\cite{MR2542144} uses a calibration built from the quartic function $\Phi$.

    For the fractional perimeter, the regularity theory developed by Caffarelli, Roquejoffre and Savin~\cite{MR2675483} again leads to the study of minimizing cones, which arise as blow-ups at boundary points.
    Savin and the third author~\cite{savin2013regularity} proved that, for every $s\in(0,1)$, the only $s$-minimal cones in $\R^2$ are half-planes. As a consequence, in dimension two the boundary of an $s$-perimeter minimizer is regular in the interior.
    Also, for $s$ sufficiently close to $1$, Caffarelli and the third author~\cite{caffarelli2013regularity} established interior regularity in every ambient dimension $n\leq7$.

    As in the classical case, the dimension bound in~\cite{caffarelli2013regularity} is sharp. Indeed, the Simons' Cone $C\subset\R^8$ minimizes the $s$-perimeter and $\partial C$ is singular at the origin.
    The minimality of $C$, which we also obtain in Corollary~\ref{cor::strict_s_min} below, was proved by the second author and Paolini~\cite{novaga2026fractional} for $s$ sufficiently close to $1$. Subsequently, del Pino and Wei~\cite{delpino2026minimality} established minimality for every $s\in(0,1)$ and obtained a lower bound for the perimeter excess that is quadratic in the volume of the symmetric difference. Both arguments use the level sets of $\Phi$ to compare $C$ with its competitors.

    On the other hand, for $s$ sufficiently small, D\'avila, del Pino and Wei~\cite{MR3798717} proved the stability of non-local Lawson cones in $\R^7$. More recently, Palatucci~\cite[Theorem~1.1]{palatucci2026singular} proved that the cone corresponding to the splitting $\R^4\times\R^3$ minimizes the $s$-perimeter for all sufficiently small $s$. Gui, Qian, Wei and Zhao~\cite{gui2026graphs} subsequently extended this result to the whole range of $s$ for which this cone is stable.
    Since the vertex of this cone is singular, the regularity result of~\cite{caffarelli2013regularity} in dimension seven cannot be extended to small values of $s$.

    In the present work, we establish the comparison underlying the calibration of $C$ separately at each radius. This allows us to replace the radial weight of the fractional kernel by an arbitrary nonnegative measure satisfying a suitable integrability condition (see Section~\ref{sec::radial_perimeters}).

%    \begin{rem}
%        Let $t>0$ and $x_0\in\partial E_t$. For every $s\in(0,1)$ and $\epsilon>0$, polar coordinates centered at $x_0$ give
%        \begin{equation*}
%            \begin{aligned}
%                &\int_{\R^8\setminus B_\epsilon(x_0)}
%                \frac{\chi_{E_t^c}(y)-\chi_{E_t}(y)}{|y-x_0|^{8+s}}\,\d y\\
%                &\qquad=\int_\epsilon^\infty
%                \frac{\haus{7}(E_t^c\cap\partial B_r(x_0))-\haus{7}(E_t\cap\partial B_r(x_0))}
%                {r^{8+s}}\,\d r.
%            \end{aligned}
%        \end{equation*}
%        A positive limit as $\epsilon\to0^+$ allows for cancellations between different radii. By~\eqref{eq::area_imbalance}, the numerator on the right-hand side is positive for every $r>0$. In particular, we can concentrate the interaction on a single sphere. Integrating the resulting perimeter comparison with respect to a nonnegative measure on the radii then yields minimality for the whole class of radial perimeters considered in Section~\ref{sec::radial_perimeters}.
%    \end{rem}

    \subsection{The spherical comparison}\label{sec::comparison}

    We denote by $\d \omega_j$ the normalized surface measure on $\S^j$. Given $d\in(0,1]$, we set
    \begin{equation*}
        p_d\coloneq\left(\sqrt{\frac{1+d}{2}}\,e_1,\sqrt{\frac{1-d}{2}}\,e_1\right)\in\S^7\cap\partial E_d,
    \end{equation*}
    where $e_1$ is the first coordinate vector of $\R^4$. Our main result reads as follows.

    \begin{theorem}\label{th::spherical_imbalance}
        For every $r>0$ and $d\in(0,1]$,
        \begin{equation*}
            S(r,d)\coloneq \int_{\S^7}\operatorname{sgn}\bigl(\Phi(p_d+r\theta)-d\bigr)\,\d \omega_7(\theta)>0.
        \end{equation*}
        More precisely,
        \begin{equation*}
            S(r,d)\geq
            \begin{cases}
                \displaystyle\frac{13d\, r^3}{5250\pi}+\frac{d^3\, r}{2100\sqrt2\,\pi^2}
                &\text{if }0<r\leq1,\\[6pt]
                \displaystyle\frac{d}{32r^2}&\text{if }r\geq1.
            \end{cases}
        \end{equation*}
    \end{theorem}

    We observe that, by Lemma~\ref{lemma::spherical_levels}, the quantity $S(r,d)$ coincides with the difference between the normalized areas of $\partial B_r(p_d)$ outside and inside $E_d$, respectively. For a sphere of radius $\rho$ centered at $x\in\partial E_t$, with $t>0$, homogeneity and rotations in the two blocks give
    \begin{equation*}
        r=\frac{\rho}{|x|}\qquad\text{and}\qquad d=\frac{t}{|x|^4}.
    \end{equation*}
    Exchanging the blocks reverses the sign of the comparison for negative levels.

    In Section~\ref{sec::radial_perimeters} we use Theorem~\ref{th::spherical_imbalance} in a calibration argument in the spirit of Cabr\'e~\cite{MR4142859} and Pagliari~\cite{MR4117514}. We deduce uniqueness up to zero-measure sets for prescribed exterior data in Corollary~\ref{cor::radial_minimality}. For the fractional perimeter, Corollary~\ref{cor::strict_s_min} bounds the perimeter excess from below by a constant times the square of the volume of the symmetric difference. For this estimate it suffices to retain the radii $\rho\geq|x|$ after averaging over directions. Combining the estimates at all radii yields a quadratic deficit for every admissible measure in Corollary~\ref{cor::radial_deficit}.

    \subsection{Outline of the proof}\label{sec::strategy}

    %The sphere passes through the origin when $r=1$. 
    In order to prove Theorem~\ref{th::spherical_imbalance}, we distinguish two cases according to whether $r\in(0,1]$ or $r> 1$.
    For $r\in(0,1]$, we use an orthogonal change of coordinates to reduce the comparison to an integral over a half-disk in Section~\ref{sec::disk}. On each semicircle of given radius, we write the angular average as a positive superposition of truncated linear functions. The aim of Section~\ref{sec::truncation} is to show that the integral is positive for each truncation level separately, as stated in Lemma~\ref{lemma::truncated_integral}.

    For $r>1$, every ray from the origin meets the sphere exactly once. In Section~\ref{sec::cone}, we write $S(r,d)=S_C(r,d)-2M(r,d)$, where $S_C(r,d)$ is the average of $\sgn\Phi$ on $\partial B_r(p_d)$ and $M(r,d)$ is the fraction of this sphere lying in $\{0<\Phi\leq d\}$. 
    %first identify the contribution of the shell between the cone and $\partial E_d$ and then compute the imbalance for the cone. 
    % A change of variables in this region yields Proposition~\ref{prop::large_radii} in Section~\ref{sec::analytic_large_radii}. 
    Combining the estimates for these two contributions in Section~\ref{sec::analytic_large_radii} completes the proof of Theorem~\ref{th::spherical_imbalance}.

    In Section~\ref{sec::sharpness}, we prove that $S(1,d)\sim\frac{9}{128}d$ as $d\searrow0$.
    Proposition~\ref{prop::small_orders} gives the joint asymptotic expansion of $S(r,d)$ at $(0,0)$.
    In particular, both powers in the small-radius estimate of Theorem~\ref{th::spherical_imbalance} are optimal, since
    \begin{equation}\label{eq::small_regimes}
        S(r,d)\sim
        \begin{cases}
            \displaystyle\frac{384}{35\pi}d^3\, r &\text{if } r=o(d),\\[5pt]
            \displaystyle\frac{16}{105\pi}d\, r^3 &\text{if } d=o(r),
        \end{cases}
        \qquad\text{as }(r,d)\to(0,0).
    \end{equation}

%   In Section~\ref{sec::truncation}, we prove monotonicity by differentiating $\sqrt{1-x^2}A_h(x)$ and obtain the large-level estimate by an integral comparison.
%    The symbolic expansion of the derivative numerator in the accompanying script \texttt{check\_algebra.py} pertains to an earlier proof.

    \subsection{Surface integration}\label{sec::surface_measure}
    Throughout the paper, all sets and functions are assumed to be measurable unless otherwise specified.

    For a direction on $\S^3$, the coordinate along any given axis has weight
    \begin{equation} \label{eq::spherical_weight}
        \sigma_3(t)\coloneq\frac{2}{\pi}\sqrt{(1-t^2)_+}.
    \end{equation}

    % ————————————————————————————————————————
    % Application to radial perimeters
    % ————————————————————————————————————————
    
    \section{Application to radial perimeters}\label{sec::radial_perimeters}
    
    In this section, we employ Theorem~\ref{th::spherical_imbalance} to prove minimality of the Simons' Cone for any radial perimeter. To this aim, let $\Omega\subset\R^8$ be bounded and open.
    We adopt the notation
    \begin{equation*}
        \Omega_\# \coloneq (\R^8\times \R^8) \setminus (\Omega^c \times \Omega^c),
    \end{equation*}
    where $\Omega^c\coloneq \R^8\setminus\Omega$.
    
    For any (Borel representative of a) set $F\subset\R^8$ and any $\rho>0$, we define
    \begin{equation*}
            \P_\rho(F,\Omega)\coloneq \frac12\int_{\R^8}\int_{\S^7} |\chi_F(x)-\chi_F(x+\rho\theta)|\chi_{\Omega_{\#}}(x,x+\rho\theta)\,\d \omega_7(\theta)\,\d x.
    \end{equation*}
    
    Notice that the map
    \begin{equation*}
        \rho\mapsto \P_\rho(F,\Omega)
    \end{equation*}
    is Borel measurable. For any nonzero positive Borel measure $\mu$ on $(0,+\infty)$ such that
    \begin{equation} \label{eq::mu_integrable}
        \int_0^{+\infty} \min(1,\rho)\,\d \mu(\rho)<\infty,
    \end{equation}
    we define the $\mu$-perimeter by
    \begin{equation*}
        \Per_\mu(F,\Omega)=\int_{(0,\infty)}\P_\rho(F,\Omega)\,\d \mu(\rho).
    \end{equation*}
    
    In particular, let $K:(0,+\infty)\to[0,+\infty)$ be a measurable function such that
    \begin{align}
        &\big|\{\rho>0:K(\rho)>0\}\big|>0,\label{eq::nonzero_K}\\
        \text{and}\quad &\int_0^{+\infty}\min\{1,\rho\}\rho^7K(\rho)\,\d \rho<+\infty.\label{eq::integrable_K}
    \end{align}
    
    Then, the positive Borel measure $\mu$ on $(0,+\infty)$ defined by
    \begin{equation*}
        \d \mu(\rho)\coloneq|\S^7|\rho^7K(\rho)\,\d \rho
    \end{equation*}
    satisfies~\eqref{eq::mu_integrable}.
    By polar coordinates and Fubini--Tonelli's Theorem, we obtain
    \begin{equation*}
        \Per_\mu(F,\Omega)
        =\frac12\iint_{\Omega_\#}|\chi_F(x)-\chi_F(y)|K(|x-y|)\,\d y\,\d x
        \eqqcolon\Per_K(F,\Omega).
    \end{equation*}
    \medskip
    
    We recall the notion of minimality with prescribed exterior data.
    \begin{definition} \label{def::minimality}
        We say that a set $E\subseteq\R^8$ is minimal (or area-minimizing) for the $\mu$-perimeter in $\Omega$ if 
        \begin{equation} \label{eq::minimality}
            \Per_\mu(E,\Omega) \leq \Per_\mu(F,\Omega),
        \end{equation}
        for all sets $F\subseteq\R^8$ such that $F\setminus\Omega=E\setminus\Omega$.
    \end{definition}
    
    The precise statement goes as follows.
    \begin{cor}\label{cor::radial_minimality}
        Let $\mu$ be a nonzero positive Borel measure on $(0,+\infty)$ satisfying~\eqref{eq::mu_integrable}. Then the Simons' Cone $C=\{\Phi<0\}$ is minimal for $\Per_\mu$, i.e., 
        \begin{equation} \label{eq::C_minimality}
            \Per_\mu(C,\Omega) \leq \Per_\mu(F,\Omega),
        \end{equation}
        for all sets $F\subseteq\R^8$ such that $F\setminus\Omega=C\setminus\Omega$.
        
        Moreover, equality holds in~\eqref{eq::C_minimality} if and only if $|F\Delta C|=0$.
    \end{cor}

    We first establish a comparison at each radius.
    \begin{lemma} \label{lemma::min_on_spheres}
        For every $\rho>0$ and every $F$ such that $F\setminus\Omega=C\setminus\Omega$, we have
        \begin{equation} \label{eq::min_on_spheres}
            \P_{\rho}(F,\Omega)-\P_{\rho}(C,\Omega) \geq \int_{F\Delta C} S\left(\frac{\rho}{|x|},\frac{|\Phi(x)|}{|x|^4}\right)\,\d x .
        \end{equation}
    \end{lemma}
%    \begin{rem}
%    	Without loss of generality, we extend by symmetry $S$ to $\{d=0\}$ by setting $S(r,0)\coloneq0$ for every $r>0$.
%    	Thus, for every $\rho>0$ and $x\in\partial C\setminus\{0\}$, we have
%    	\begin{equation*}
%    		S\left(\frac{\rho}{|x|},\frac{|\Phi(x)|}{|x|^4}\right)
%    		=S\left(\frac{\rho}{|x|},0\right)=0.
%    	\end{equation*}
%    \end{rem}
	\begin{rem}
		By symmetry, $S(r,0)=0$ for every $r>0$. For each $\rho>0$, we extend the function
        \begin{equation*}
            x\longmapsto S\left(\frac{\rho}{|x|},\frac{|\Phi(x)|}{|x|^4}\right),
            \qquad x\in\R^8\setminus\partial C,
        \end{equation*}
        by zero on the zero-measure set $\partial C$, including the origin.
    \end{rem}
    
    \begin{proof}
        For each $\theta\in\S^7$, the contributing points lie in
        $\Omega\cup(\Omega-\rho\theta)$. Indeed,
        \begin{equation*}
        	\chi_{\Omega_\#}(x,x+\rho\theta)
        	=\chi_{\Omega\cup(\Omega-\rho\theta)}(x)
        	\leq\chi_\Omega(x)+\chi_{\Omega-\rho\theta}(x).
        \end{equation*}
        Since $|\chi_F(x)-\chi_F(x+\rho\theta)|\leq1$ and $\omega_7(\S^7)=1$, Fubini--Tonelli's Theorem and translation invariance of Lebesgue measure give
        \begin{equation}\label{eq::finite_P}
        	\begin{split}
        		&\P_\rho(F,\Omega) \leq\frac{1}{2}\int_{\S^7}\int_{\R^8}
        		\big(\chi_\Omega(x)+\chi_{\Omega-\rho\theta}(x)\big) \,\d x\,\d \omega_7(\theta)\\
        		&\qquad=\frac{1}{2}\int_{\S^7} \big(|\Omega|+|\Omega-\rho\theta|\big)\,\d \omega_7(\theta) =|\Omega|\int_{\S^7}\d \omega_7(\theta)=|\Omega|.
        	\end{split}
        \end{equation}
        
        To lighten the notation, let us set $u\coloneq\chi_C$ and $w\coloneq \chi_F - u$. Let us also define $\zeta(x,y)\coloneq\sgn(\Phi(y)-\Phi(x))$.
        The function $\zeta$ is antisymmetric and, for any $v:\R^8\to\R$ and all $x,y\in\R^8$, it satisfies
        \begin{equation} \label{eq::zeta_calib}
            |v(x)-v(y)| \geq \zeta(x,y)(v(x)-v(y)).
        \end{equation}
        Equality holds for $v=u$, since $\zeta(x,y)=\sgn(u(x)-u(y))$ whenever
        $u(x)\neq u(y)$. Applying~\eqref{eq::zeta_calib} to $v=\chi_F$ and
        subtracting the equality for $u$ gives
        \begin{equation*}
            |\chi_F(x)-\chi_F(y)|-|u(x)-u(y)|
            \geq\zeta(x,y)\big(w(x)-w(y)\big).
        \end{equation*}
        Setting $y=x+\rho\theta$ and integrating, we obtain
        \begin{equation}\label{eq::C_sphere_min1}
            \begin{split}
                &\P_\rho(F,\Omega)-\P_\rho(C,\Omega)\\
                &\quad\geq\frac12\int_{\R^8}\int_{\S^7}\zeta(x,x+\rho\theta)
                \big(w(x)-w(x+\rho\theta)\big)
                \chi_{\Omega_\#}(x,x+\rho\theta)\,\d \omega_7(\theta)\,\d x\\
                &\quad=\int_\Omega w(x)\int_{\S^7}\zeta(x,x+\rho\theta)\,\d \omega_7(\theta)\,\d x.
            \end{split}
        \end{equation}
        Indeed, the measure-preserving involution
        $(x,\theta)\mapsto(x+\rho\theta,-\theta)$ exchanges $x$ and $x+\rho\theta$.
        Since $\chi_{\Omega_\#}$ is symmetric and $\zeta$ is antisymmetric,
        the term containing $-w(x+\rho\theta)$ gives the same integral as the term
        containing $w(x)$. Finally, $w(x)\chi_{\Omega_\#}(x,y)=w(x)$ since $w=0$ on $\Omega^c$.

        Recall that $\Phi$ satisfies 
        \begin{align}
            \label{eq::Phi_antisymm}&\Phi(X,Y) = - \Phi(Y,X)\\
            \label{eq::Phi_radial}\text{and}\quad &\Phi(R(X,Y)) = \Phi(X,Y),
        \end{align}
        for any transformation $R\in SO(4)\times SO(4)$. Moreover, we have that
        \begin{equation} \label{eq::alt_Phi}
            \Phi(X,Y) = \left(|X|^2-|Y|^2\right) |(X,Y)|^2.
        \end{equation}
        
        For a given $x=(X,Y)\in\R^8\setminus\partial C$, consider $d\coloneq\frac{|\Phi(x)|}{|x|^4}$.
        From~\eqref{eq::alt_Phi}, we infer that
        \begin{equation*}
            \frac{|X|^2}{|x|^2}=\frac12\left(1+\frac{\Phi(x)}{|x|^4}\right)
            \quad\text{and}\quad
            \frac{|Y|^2}{|x|^2}=\frac12\left(1-\frac{\Phi(x)}{|x|^4}\right).
        \end{equation*}
        
        Let now $R\in SO(4)\times SO(4)$ such that $Rx=(|X|e_1,|Y|e_1)$, and let $T:\R^4\times\R^4\to\R^4\times\R^4$ be the exchange of the two $\R^4$-blocks, namely $T(X,Y)\coloneq (Y,X)$. Then, we define
        \begin{equation}
        	\Upsilon \coloneq 
        	\begin{cases}
        		R,\quad&\text{if $\Phi(x)>0$,}\\
        		T\circ R,\quad&\text{if $\Phi(x)<0$.}
        	\end{cases}
        \end{equation}
        Notice that $\Upsilon\left(\frac{x}{|x|}\right)=p_d$. Furthermore, by~\eqref{eq::Phi_antisymm} and~\eqref{eq::Phi_radial}, we have that
        \begin{equation}
        	\Phi(\Upsilon y)=\sgn(\Phi(x))\Phi(y),
        \end{equation}
        for every $y\in\R^8$.
        Therefore, since $\Phi$ is $4$-homogeneous, we deduce that
        \begin{equation*}
            \zeta(x,x+\rho\theta)=\sgn(\Phi(x))\, \sgn\left(\Phi\left(p_d+\frac{\rho}{|x|}\Upsilon\theta\right)-d\right).
        \end{equation*}
        
        Consequently, employing the change of variables $\eta=\Upsilon\theta$ and recalling that $\Upsilon$ preserves the normalized surface measure on $\S^7$, we obtain
        \begin{equation}\label{eq::C_sphere_min3}
            \begin{split}
                &\int_{\S^7}\zeta(x,x+\rho\theta)\,\d \omega_7(\theta)
                =\sgn(\Phi(x))\int_{\S^7}\sgn\left(\Phi\left(p_d+\frac{\rho}{|x|}\eta\right)-d\right)\,\d \omega_7(\eta)\\
                &\qquad=\sgn(\Phi(x))\,S\left(\frac{\rho}{|x|},d\right).
            \end{split}
        \end{equation}
        Plugging~\eqref{eq::C_sphere_min3} into~\eqref{eq::C_sphere_min1}, and using
        $w(x)\sgn(\Phi(x))=\chi_{F\Delta C}(x)$ for almost every $x\in\R^8$, we obtain
        \begin{equation}
        	\begin{split}
        		&\P_\rho(F,\Omega)-\P_\rho(C,\Omega) \geq \int_\Omega w(x)\sgn(\Phi(x))\,S\left(\frac{\rho}{|x|},d\right)\,\d x\\
        		&\qquad=\int_{F\Delta C} S\left(\frac{\rho}{|x|},d\right)\,\d x,
        	\end{split}
        \end{equation}
        proving~\eqref{eq::min_on_spheres}.
    \end{proof}
    
    \begin{proof}[Proof of Corollary~\ref{cor::radial_minimality}]
        We claim that
        \begin{equation} \label{eq::better_estimate_P_C}
            \P_\rho(C,\Omega) \leq \min\{1,\rho\}C_\Omega,
        \end{equation}
        for some constant $C_\Omega$ depending only on $\Omega$.
        For $\rho\geq1$ this follows from~\eqref{eq::finite_P}. For $\rho\in(0,1]$, a segment with endpoints on opposite sides of the cone meets $\partial C$. As in the proof of~\eqref{eq::C_sphere_min1}, we exchange the endpoints by the involution $(x,\theta)\mapsto(x+\rho\theta,-\theta)$. Using
        $\chi_{\Omega_\#}(x,y)\leq\chi_\Omega(x)+\chi_\Omega(y)$, we obtain
        \begin{equation*}
            \P_\rho(C,\Omega)\leq\int_\Omega\int_{\S^7}
            |\chi_C(x)-\chi_C(x+\rho\theta)|\,\d \omega_7(\theta)\,\d x
            \leq|\Omega\cap\mathcal N_\rho(\partial C)|,
        \end{equation*}
        where $\mathcal N_\rho(\partial C)$ is the closed $\rho$-cylindrical neighborhood of $\partial C$.
        Let $L$ be such that $\Omega\subset B_L$. Since $(X,Y)\mapsto |X|-|Y|$ is $\sqrt2$-Lipschitz and vanishes on $\partial C$, we have that 
        \begin{equation*}
            |\Omega\cap\mathcal N_\rho(\partial C)| \leq |\S^3|^2\int_0^L u^3 \int_{[0,L]\cap[u-\sqrt2\rho,u+\sqrt2\rho]}v^3\,\d v\,\d u \leq\frac{|\S^3|^2L^7}{\sqrt2}\rho,
        \end{equation*}
        concluding the proof of~\eqref{eq::better_estimate_P_C}.

        Thus, by~\eqref{eq::mu_integrable} and~\eqref{eq::better_estimate_P_C}, we have $\Per_\mu(C,\Omega)<+\infty$.
        %If $\Per_\mu(F,\Omega)=+\infty$, the comparison is strict. Otherwise, integrating Lemma~\ref{lemma::min_on_spheres} gives
        
        Also, recalling the definition of $\Per_\mu$, we deduce from Lemma~\ref{lemma::min_on_spheres} that
        \begin{equation} \label{eq::strict_ineq}
            \Per_\mu(F,\Omega)-\Per_\mu(C,\Omega)
            \geq\int_{(0,+\infty)}\int_{F\Delta C}
            S\left(\frac{\rho}{|x|},\frac{|\Phi(x)|}{|x|^4}\right)\,\d x\,\d \mu(\rho).
        \end{equation}
        
        As a consequence, if $|F\Delta C|>0$, Theorem~\ref{th::spherical_imbalance} and the fact that $\mu$ is nonzero give strict minimality.
        Conversely, whenever $|F\Delta C|=0$, invariance under modifications on zero-measure sets gives equality.
    \end{proof}
    
    We observe that, taking $K(\rho) \coloneq \rho^{-8-s}$, with $s\in(0,1)$, we retrieve the usual fractional perimeter. For this particular choice of $K$, we improve the quantitative strict minimality of the Simons' Cone for $\Per_s$ in~\cite[Theorem 1.1]{delpino2026minimality}.
    
    \begin{cor}[Quantitative strict minimality for $\Per_s$]\label{cor::strict_s_min}
        Let $\Omega\subset B_R$, for some $R>0$. Then, we have that
        \begin{equation} \label{eq::strict_s_min}
            \Per_s(F,\Omega)-\Per_s(C,\Omega)\geq\frac{8+s}{96(2+s)R^{8+s}}\,|F\Delta C|^2 ,
        \end{equation}
        for all sets $F\subseteq\R^8$ such that $F\setminus\Omega=C\setminus\Omega$.
    \end{cor}
    \begin{proof}
        We may assume that $\Per_s(F,\Omega)<+\infty$. Let us set
        \begin{equation}\label{eq::normalized_level}
            d(x)\coloneq\frac{|\Phi(x)|}{|x|^4}\quad\text{for }x\ne0
            \qquad\text{and}\qquad d(0)\coloneq0.
        \end{equation}

        We apply~\eqref{eq::strict_ineq} with $\d \mu(\rho)\coloneq|\S^7|\rho^{-1-s}\,\d \rho$.
        By Theorem~\ref{th::spherical_imbalance}, the integrand is nonnegative.
        Hence, by Fubini--Tonelli's Theorem, restricting to $\rho\geq|x|$ and setting
        $r\coloneq\frac{\rho}{|x|}$, we obtain
        \begin{equation} \label{eq::strict_s_min_proof1}
            \begin{split}
                &\Per_s(F,\Omega)-\Per_s(C,\Omega) \geq|\S^7|\int_{F\Delta C}|x|^{-s} \int_1^{+\infty}\frac{S(r,d(x))}{r^{1+s}}\,\d r\,\d x\\
                &\qquad\qquad\geq\frac{|\S^7|}{32(2+s)} \int_{F\Delta C}|x|^{-s}d(x)\,\d x,
            \end{split}
        \end{equation}
        since $S(r,d(x))\geq\frac{d(x)}{32r^2}$ for $r\geq1$ and
        $\int_1^{+\infty}r^{-3-s}\,\d r=\frac{1}{2+s}$.

        Following~\cite[proof of Theorem~1.1]{delpino2026minimality}, we apply the
        layer-cake representation to $w_s(x)\coloneq |x|^{-s}d(x)$ for $x\neq0$,
        with $w_s(0)\coloneq0$. For $t\geq0$, applying Lemma~\ref{lemma::quartic_sublevel_volume}
        with $f(\rho)\coloneq t\rho^s$ gives
        \begin{equation}\label{eq::set_estimate}
            \begin{split}
                &|\{x\in B_R:w_s(x)\leq t\}| =|\{x\in B_R\setminus\{0\}:|\Phi(x)|\leq t|x|^{4+s}\}|\\
                &\qquad\qquad\leq\frac{3|\S^7|t}{2}\int_0^R\rho^{7+s}\,\d \rho =\frac{3|\S^7|R^{8+s}}{2(8+s)}\,t.
            \end{split}
        \end{equation}
        Set $A_{R,s}\coloneq\frac{3|\S^7|R^{8+s}}{2(8+s)}$.
        Since $F\Delta C\subseteq\Omega\subset B_R$, it follows from~\eqref{eq::set_estimate} that
        \begin{equation}\label{eq::strict_s_min_proof2}
            \begin{split}
                &\int_{F\Delta C}w_s(x)\,\d x=\int_0^{+\infty}|\{x\in F\Delta C:w_s(x)>t\}|\,\d t\\
                &\qquad\geq\int_0^{\frac{|F\Delta C|}{A_{R,s}}} \big(|F\Delta C|-A_{R,s}t\big)\,\d t =\frac{8+s}{3|\S^7|R^{8+s}}|F\Delta C|^2.
            \end{split}
        \end{equation}
        Plugging~\eqref{eq::strict_s_min_proof2} into~\eqref{eq::strict_s_min_proof1} gives
        \begin{equation*}
            \Per_s(F,\Omega)-\Per_s(C,\Omega)
            \geq\frac{|\S^7|}{32(2+s)}\frac{8+s}{3|\S^7|R^{8+s}}|F\Delta C|^2
            =\frac{8+s}{96(2+s)R^{8+s}}|F\Delta C|^2.
        \end{equation*}
    \end{proof}
    
	We stress that the argument in the proof of Corollary~\ref{cor::strict_s_min} involves only the large-radius comparison.
    For a general measure $\mu$, we need to account for the contribution on $\partial B_r$, for all $r>0$, since the measure may concentrate on arbitrarily small spheres.

    \begin{cor}[Quadratic deficit for radial measures]\label{cor::radial_deficit}
        Under the assumptions of Corollary~\ref{cor::radial_minimality}, let $\Omega\subset B_R$ and $\underline{m}(u)\coloneq\min\{u^3,u^{-2}\}$, for $u>0$.
        
        Then,
        \begin{equation*}
            \Per_\mu(F,\Omega)-\Per_\mu(C,\Omega)
            \geq\frac{13|F\Delta C|^2}{21000\pi|B_R|}
            \int_{(0,+\infty)} \underline{m}\left(\frac{\rho}{R}\right)\,\d \mu(\rho),
        \end{equation*}
        for every set $F\subseteq\R^8$ such that $F\setminus\Omega= C\setminus\Omega$.
    \end{cor}
    \begin{proof}
        We start from~\eqref{eq::strict_ineq} and estimate the spherical imbalance at every radius.
        We observe that $0<\underline{m}\left(\frac{\rho}{R}\right)\leq\max\{1,\frac{1}{R}\}\min\{1,\rho\}$. Therefore, Theorem~\ref{th::spherical_imbalance} gives
        \begin{equation*}
            S(r,d)\geq\frac{13}{5250\pi}\,d\,\underline{m}(r).
        \end{equation*}
        For $t\in(0,1]$, comparison of the two powers gives
        $\underline{m}\left(\frac{u}{t}\right)\geq t^2\underline{m}(u)$. Thus, with $d(x)$ as in~\eqref{eq::normalized_level} and
        $w(x)\coloneq\left(\frac{|x|}{R}\right)^2d(x)$, for almost every $x\in B_R$ we have
        \begin{equation} \label{eq::S_lower_bound_mu}
            S\left(\frac{\rho}{|x|},d(x)\right)\geq \frac{13}{5250\pi}w(x)\underline{m}\left(\frac{\rho}{R}\right).
        \end{equation}
        For $y\geq0$, applying Lemma~\ref{lemma::quartic_sublevel_volume}
        with $f(\rho)\coloneq\frac{yR^2}{\rho^2}$ gives
        \begin{equation*}
            \begin{split}
                &|\{x\in B_R:w(x)\leq y\}| =|\{x\in B_R\setminus\{0\}:|\Phi(x)|\leq yR^2|x|^2\}|\\
                &\qquad\qquad\leq\frac{3|\S^7|yR^2}{2}\int_0^R\rho^5\,\d \rho =\frac{|\S^7|R^8}{4}\,y=2|B_R|y.
            \end{split}
        \end{equation*}
        Thus, the layer-cake representation yields
        \begin{equation} \label{eq::defect_mu_layer_cake}
            \int_{F\Delta C}w(x)\,\d x
            \geq\int_0^{\frac{|F\Delta C|}{2|B_R|}}\big(|F\Delta C|-2|B_R|y\big)\,\d y=\frac{|F\Delta C|^2}{4|B_R|}.
        \end{equation}
        Inserting~\eqref{eq::S_lower_bound_mu} into~\eqref{eq::strict_ineq} and using~\eqref{eq::defect_mu_layer_cake}, we obtain the desired result.
    \end{proof}

    % ————————————————————————————————————————
    % Reduction to an integral over a half-disk
    % ————————————————————————————————————————

    \section{Reduction to an integral over a half-disk for small radii}\label{sec::disk}

    Let $r\in(0,1]$. Moreover, we assume $d\in(0,1)$, as the case $d=1$ will follow by continuity (see Lemma~\ref{lemma::spherical_levels}).
    We rewrite $S(r,d)$ as a weighted integral over the half-disk
    \begin{equation*}
        D_r\coloneq\{(w,z)\in\R^2:(w-1)^2+z^2<r^2,\ z>0\}.
    \end{equation*}
%    We first integrate over the ball $B_r(p_d)$. This allows us to use polar coordinates separately in the two copies of $\R^4$. After integrating out the angular variables, we recover the spherical imbalance by differentiation with respect to $r$.
	To do so, we first consider the volume imbalance in $B_r(p_d)$. Then, we use polar coordinates in $\R^4\times\R^4$, and we recover the spherical imbalance by differentiation with respect to $r$.
	
	We set
	\begin{equation}\label{eq::volume_imbalance}
		V(r,d)\coloneq\frac1{|\S^7|}\int_{B_r(p_d)}\sgn\bigl(\Phi(y)-d\bigr)\,\d y
		=\int_0^r \rho^7 S(\rho,d)\,\d \rho,
	\end{equation}
	where the last equality follows by taking polar coordinates centered at $p_d$.
	%To place the center of the ball on the first coordinate axis, let

    \subsection{Polar coordinates in $\R^4\times\R^4$}\label{sec::volume_imbalance}

    To compute the integral over $B_r(p_d)$ in~\eqref{eq::volume_imbalance}, we first move the center of the ball to $(e_1,0)$ and then introduce polar coordinates in each copy of $\R^4$.

    To this end, let $\alpha_\pm\coloneq\sqrt{\frac{1\pm d}{2}}$ and consider the transformation
    \begin{equation}\label{eq::block_rotation}
        R(W,Z)\coloneq(\alpha_+W+\alpha_-Z,\alpha_-W-\alpha_+Z).
    \end{equation}
    Since $\alpha_+^2+\alpha_-^2=1$, the map $R$ is orthogonal and hence $|\det R|=1$. Moreover, $R(e_1,0)=p_d$. Writing $(X,Y)\coloneq R(W,Z)$, we obtain
    \begin{equation} \label{eq::ball_pd_condition}
        (X,Y)\in B_r(p_d)\quad\text{if and only if}\quad |W-e_1|^2+|Z|^2<r^2.
    \end{equation}

    For all $(W,Z)\in(\R^4\times\R^4)\setminus\{|W|\,|Z|=0\}$, we set
    \begin{equation}\label{eq::block_coordinates}
        w\coloneq |W|,\quad z\coloneq |Z|,\quad
        \widehat{W}\coloneq \frac{W}{w},\quad\text{and}\quad \widehat{Z}\coloneq \frac{Z}{z},
    \end{equation}
    so that~\eqref{eq::ball_pd_condition} reads
    \begin{equation}\label{eq::cap_condition}
        (w-1)^2+z^2+2w(1-\widehat{W}\cdot e_1)<r^2.
    \end{equation}
    
\begin{figure}[htbp]
        \centering
        \begin{tikzpicture}[x=6cm,y=6cm,>=stealth,font=\small]
            \coordinate (O) at (1,0);
            \coordinate (P) at ({1+.56*cos(52)},{.56*sin(52)});
            \fill[teal!7] (.16,0) arc[start angle=180,end angle=0,radius=.84] -- cycle;
            \draw[->] (-.025,0) -- (1.98,0) node[right] {$w$};
            \draw[->] (0,-.045) -- (0,.93) node[above] {$z$};
            \foreach \rad in {.24,.40,.70}{
                \draw[black!45,densely dashed] ({1-\rad},0) arc (180:0:\rad);
            }
            \draw[teal!65!black,thick] (.16,0) arc (180:0:.84);
            \draw[teal!65!black,very thick] (.44,0) arc (180:0:.56);
            \draw[black!65,dashed] (P) -- (P |- O);
            \draw[<->] (1,-.116) -- ({1+.56*cos(52)},-.116)
                node[midway,below] {$hx$};
            \draw[->,thick] (O) -- (P) node[midway,above=5pt, left=5pt, fill=white] {$h$}; %{$h\coloneq r\ell$};
            \draw (1.13,0) arc (0:52:.13);
            \node[fill=white, right=-3pt] at (1.172,.076) {$\varphi$};
            \fill (P) circle (1.4pt) node[above=5pt, right=5pt,fill=white,inner sep=1pt] {$(w,z)$};
            \node[anchor=west,fill=white,inner sep=1pt] at (1.365,.218) {$h\sqrt{1-x^2}$};
            \foreach \a/\lab in {.16/{1-r},1/{1},1.84/{1+r}}{
                \fill (\a,0) circle (1.2pt) node[below=2pt] {$\lab$};
            }
            \node[teal!65!black, fill=white] at (.4,.7) {$D_r$};
        \end{tikzpicture}
        \caption{The half-disk of admissible radii.}
        	%On the highlighted semicircle centered at $(1,0)$, the angle $\varphi$ ranges from $0$ to $\pi$. With $x=\cos\varphi$ we have $w=1+hx$ and $z=h\sqrt{1-x^2}$.}
        \label{fig::half_disk}
    \end{figure}
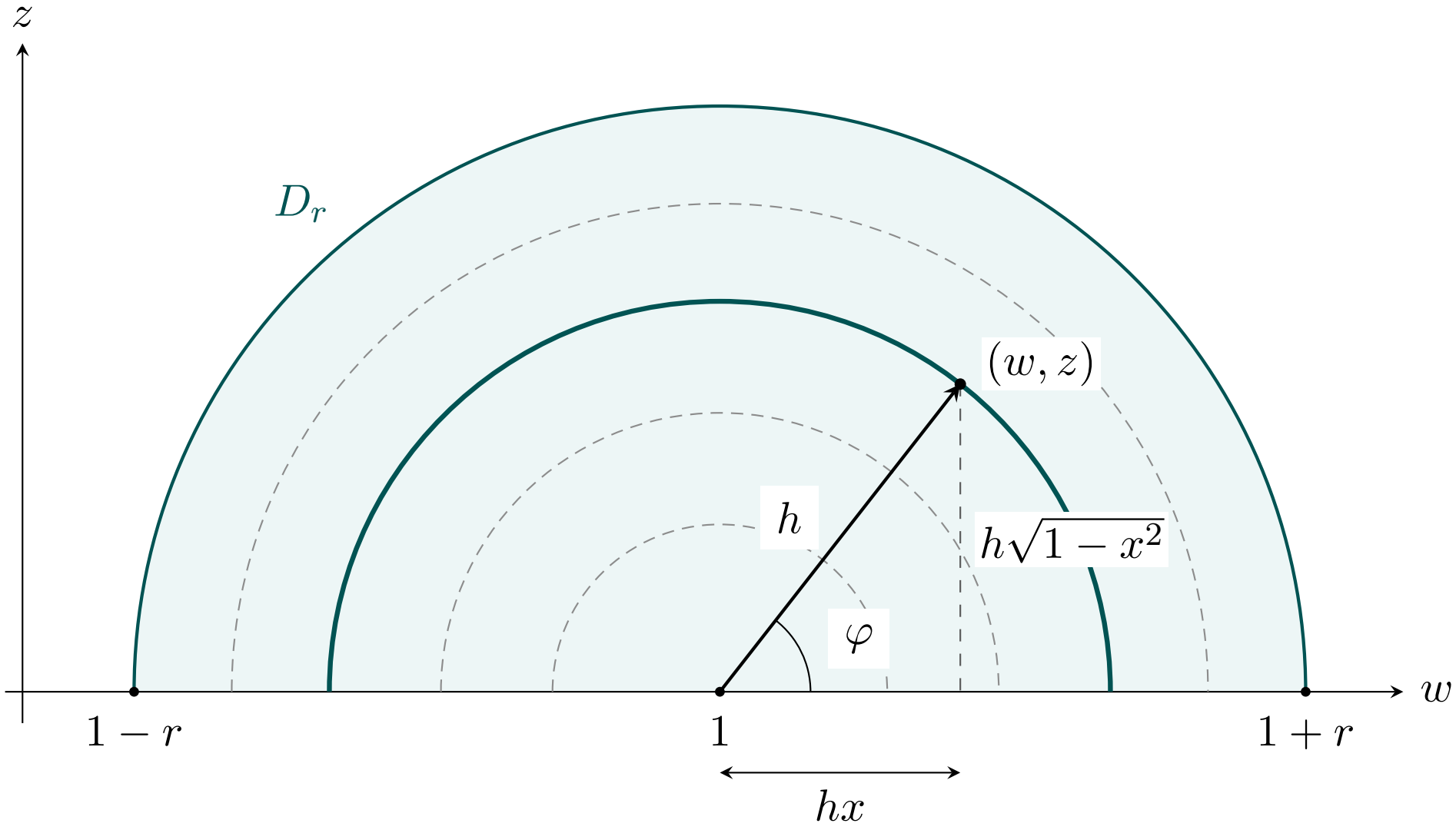

    We observe that $\widehat{Z}$ may vary in the whole $\S^3$. Moreover, we have that
    \begin{equation}
    	(w-1)^2+z^2 \leq (w-1)^2+z^2+2w(1-\widehat{W}\cdot e_1),
    \end{equation}
    with equality when $\widehat{W}= e_1$. Therefore, we deduce that
    \begin{equation}
    	(w,z)\in D_r\quad\text{if and only if}\quad
    	\text{there exists $\widehat{W}\in\S^3$ such that~\eqref{eq::cap_condition} holds true.}
    \end{equation}
    In particular, for all $r\in(0,1]$, any $(w,z)\in D_r$ satisfies $w>1-r\geq0$. See Figure~\ref{fig::half_disk} for a representation of the geometry involved here.
%    Thus $\widehat{Z}$ is unrestricted. Moreover, the left-hand side is minimized at $\widehat{W}=e_1$, so an admissible direction $\widehat{W}$ exists precisely when $(w,z)\in D_r$. Notice that $w>1-r\geq0$ throughout $D_r$ (even for $r=1$). See Figure~\ref{fig::half_disk} for a representation of the geometry involved here.
	
	Besides, the volume element of the transformed set is given by
	\begin{equation} \label{eq::ang_vol_form}
		\d W\,\d Z=|\S^3|^2 w^3z^3\,\d \omega_3(\widehat{W})\,\d \omega_3(\widehat{Z})\,\d w\,\d z.
	\end{equation}
	
	%It remains to compute the fraction of directions $\widehat{W}$ satisfying~\eqref{eq::cap_condition}. 
	For later convenience, applying~\eqref{eq::coordinate_weight} with axis $e_1$, we also define
	\begin{equation}\label{eq::cap_fraction}
		C_r(w,z)\coloneq
		\int_{\S^3}\chi_{\{|w\widehat{W}-e_1|^2+z^2<r^2\}}\,\d \omega_3(\widehat{W})
		=\int_{\frac{1+w^2+z^2-r^2}{2w}}^{+\infty} \sigma_3(t)\,\d t,
	\end{equation}
	where $\sigma_3$ is as in~\eqref{eq::spherical_weight}. In particular, $C_r$ vanishes outside $D_r$ for $w,z>0$.
	
    \subsection{Angular integral representation for the volume imbalance}\label{sec::angular_averages}

    By integrating over the directions $\widehat{W}$ and $\widehat{Z}$ in~\eqref{eq::block_coordinates}, we obtain a formula for $V(r,d)$ in which $r$ appears only through the cap fraction $C_r$ defined in~\eqref{eq::cap_fraction}.

    To this end, for $w,z>0$, we set
    \begin{equation*}
        A(w,z)\coloneq\frac{w^2-z^2-(w^2+z^2)^{-1}}{2wz}
        \qquad\text{and}\qquad
        \kappa\coloneq\frac{d}{\sqrt{1-d^2}}.
    \end{equation*}
    Also, for $a\in\R$, we define
    \begin{equation}\label{eq::angular_profile}
        g(a)\coloneq\int_{-1}^1\sgn(\eta+a)\sigma_3(\eta)\,\d \eta
        =\frac4\pi\int_0^a\sqrt{(1-\eta^2)_+}\,\d \eta.
    \end{equation}

    \begin{lemma}\label{lemma::volume_half_disk}
        Let $r\in(0,1]$ and $d\in(0,1)$. Then,
        \begin{equation}\label{eq::volume_half_disk}
            V(r,d)=12\int_0^\infty\int_0^\infty w^3z^3C_r(w,z)g\bigl(\kappa A(w,z)\bigr)\,\d z\,\d w.
        \end{equation}
    \end{lemma}
    \begin{proof}
        We first integrate with respect to $\widehat{Z}$. Setting $\eta\coloneq\widehat{W}\cdot\widehat{Z}$ and recalling~\eqref{eq::block_rotation} and~\eqref{eq::block_coordinates}, we obtain
        \begin{align}
            &|X|^2+|Y|^2=w^2+z^2\\
            \text{and}\quad&|X|^2-|Y|^2=d\, (w^2-z^2)+2\sqrt{1-d^2}\,wz\eta.
            %\end{split}
        \end{align}
        Thus, by~\eqref{eq::alt_Phi}, we find
        \begin{equation*}
            \begin{split}
                &\Phi(X,Y)-d =(|X|^2+|Y|^2)(|X|^2-|Y|^2)-d\\
                &\qquad=(w^2+z^2)\big[d\, (w^2-z^2)+2\sqrt{1-d^2}\,wz\eta\big]-d\\
                &\qquad=d\, (w^4-z^4-1)+2\sqrt{1-d^2}\,wz(w^2+z^2)\eta\\
                &\qquad=2\sqrt{1-d^2}\,wz(w^2+z^2)\big(\eta+\kappa A(w,z)\big).
            \end{split}
        \end{equation*}

        Consequently, since $2\sqrt{1-d^2}\,wz(w^2+z^2)>0$, we have that
        \begin{equation*}
            \sgn(\Phi(X,Y)-d)=\sgn(\eta+\kappa A(w,z)).
        \end{equation*}
        Applying~\eqref{eq::coordinate_weight} with axis $\widehat{W}$ and recalling~\eqref{eq::angular_profile}, we obtain
        \begin{equation} \label{eq::ang_g}
                \int_{\S^3}\sgn\bigl(\Phi(R(W,z\widehat{Z}))-d\bigr)\,\d \omega_3(\widehat{Z})
                =\int_{-1}^1\sgn\bigl(\eta+\kappa A(w,z)\bigr)\sigma_3(\eta)\,\d \eta =g\bigl(\kappa A(w,z)\bigr).
        \end{equation}
        We observe that the right-hand side of~\eqref{eq::ang_g} is independent of $\widehat{W}$.

        Therefore, plugging~\eqref{eq::ang_vol_form},~\eqref{eq::cap_fraction}, and~\eqref{eq::ang_g} into~\eqref{eq::volume_imbalance} and recalling that $\frac{|\S^3|^2}{|\S^7|}=12$ by~\eqref{eq::sphere_area_ratio}, we infer that
%    \begin{equation}\label{eq::volume_half_disk}
%    	\begin{split}
%    		&V(r,d) \\
%    		= &\frac{|\S^3|^2}{|\S^7|} \int_0^\infty\int_0^\infty w^3z^3 \int_{\S^3} \chi_{\{|w\widehat W-e_1|^2+z^2<r^2\}}\\
%    		&\qquad\cdot\left(\int_{\S^3} \sgn\bigl(\Phi(R(w\widehat W,z\widehat Z))-d\bigr) \,\d \omega_3(\widehat Z)\right)\d \omega_3(\widehat W)\,\d z\,\d w\\
%    		=&12\int_0^\infty\int_0^\infty w^3z^3g(\kappa A(w,z)) \left( \int_{\S^3} \chi_{\{|w\widehat W-e_1|^2+z^2<r^2\}} \,\d \omega_3(\widehat W) \right)\d z\,\d w\\
%    		=&12\int_0^\infty\int_0^\infty w^3z^3C_r(w,z)g(\kappa A(w,z))\,\d z\,\d w.
%    	\end{split}
%    \end{equation}
        \begin{equation*}
            \begin{split}
                &V(r,d) =12\int_0^\infty\int_0^\infty w^3z^3g(\kappa A(w,z)) \left( \int_{\S^3} \chi_{\{|w\widehat W-e_1|^2+z^2<r^2\}} \,\d \omega_3(\widehat W) \right)\d z\,\d w\\
                &\qquad=12\int_0^\infty\int_0^\infty w^3z^3C_r(w,z)g(\kappa A(w,z))\,\d z\,\d w.
            \end{split}
        \end{equation*}
    \end{proof}

    \subsection{Recovery of the spherical imbalance}\label{sec::recover_sphere}

    We now recover the spherical imbalance $S(r,d)$ by differentiating the formula for $V(r,d)$ in Lemma~\ref{lemma::volume_half_disk} with respect to $r$.

    \begin{lemma}\label{lemma::sphere_half_disk}
        Let $r\in(0,1]$ and $d\in(0,1)$. For $(w,z)\in D_r$, let
        \begin{equation*}
            m\coloneq\frac{r^2-(w-1)^2-z^2}{2w}.
        \end{equation*}
        Then,
        \begin{equation}\label{eq::sphere_half_disk}
            S(r,d)=\frac{24}{\pi r^6}\iint_{D_r} w^2z^3\sqrt{m(2-m)}\,g\bigl(\kappa A(w,z)\bigr)\,\d z\,\d w.
        \end{equation}
    \end{lemma}
    \begin{proof}
        We observe that the right-hand side of~\eqref{eq::volume_half_disk} depends on $r$ only through $C_r$.
        Since $\sigma_3$ is continuous, differentiating~\eqref{eq::cap_fraction} gives
        \begin{equation}\label{eq::cap_derivative}
            \partial_r C_r(w,z)=\frac rw \sigma_3\left(\frac{1+w^2+z^2-r^2}{2w}\right).
        \end{equation}
        For $r\in(0,1]$, we have that $\partial_r C_r$ vanishes outside $D_r$. Since $|g|\leq1$ and $\sigma_3\leq\frac{2}{\pi}$, we have
        \begin{equation} \label{eq::recover_sphere_estimate1}
            w^3z^3|\partial_r C_r(w,z)|\,|g(\kappa A(w,z))| \leq\frac2\pi w^2z^3\chi_{(0,2)\times(0,1)}(w,z).
        \end{equation}
        Thus, for any $\epsilon\neq0$ such that $r+\epsilon\in(0,1]$, the Mean Value Theorem
        and~\eqref{eq::recover_sphere_estimate1} give
        \begin{equation*}
            w^3z^3\left|\frac{C_{r+\epsilon}(w,z)-C_r(w,z)}{\epsilon}\right| |g(\kappa A(w,z))| \leq\frac{2}{\pi}w^2z^3\chi_{(0,2)\times(0,1)}(w,z),
        \end{equation*}
        where the right-hand side belongs to $L^1(\R^2)$. Thus, by the Dominated Convergence Theorem, we may differentiate~\eqref{eq::volume_half_disk} under the integral sign, taking the left derivative at $r=1$.
        Consequently, by the continuity of $S$ given by Lemma~\ref{lemma::spherical_levels}, we deduce from~\eqref{eq::volume_imbalance} and~\eqref{eq::cap_derivative} that
%    The integral of the right-hand side is $\frac{2}{\pi}\frac{8}{3}\frac{1}{4}=\frac{4}{3\pi}$.
%    The Dominated Convergence Theorem therefore permits differentiation under the integral sign,
%    with the left derivative at $r=1$.
%    By the continuity of $S$ and~\eqref{eq::volume_imbalance}, we obtain
        \begin{equation}\label{eq::sphere_cap_integral}
            \begin{split}
                &S(r,d)=\frac{\partial_r V(r,d)}{r^7}
                =\frac{12}{r^7}\int_0^{+\infty}\int_0^{+\infty} w^3z^3 \partial_r C_r(w,z)\,g\bigl(\kappa A(w,z)\bigr)\,\d z\,\d w\\
                &\qquad=\frac{12}{r^6}\iint_{D_r}w^2z^3 \sigma_3\left(\frac{1+w^2+z^2-r^2}{2w}\right)g(\kappa A(w,z))\,\d z\,\d w.
            \end{split}
        \end{equation}

        We observe that $m\in(0,1)$ for all $(w,z)\in D_r$. Then,
        \begin{equation}
            \sigma_3\left(\frac{1+w^2+z^2-r^2}{2w}\right) = \sigma_3(1-m) =\frac2\pi\sqrt{1-(1-m)^2} =\frac2\pi\sqrt{m(2-m)}.
        \end{equation}
        Substituting this identity into~\eqref{eq::sphere_cap_integral} gives~\eqref{eq::sphere_half_disk}, as desired.
    \end{proof}

%	\subsection{Integral over a half-disk when$d=1$}
%    For the case $d=1$, observe that the transformation $R$ boils down to $(X,Y)\coloneq(W,-Z)$, and
%    \begin{equation*}
%    	\Phi(W,-Z)-1=2wz(w^2+z^2)A(w,z).
%    \end{equation*}
%    Hence $\sgn\left(\Phi(W,-Z)-1\right)$ is independent of both $\widehat{W}$ and $\widehat{Z}$.
%    Consequently, the angular integration in Subsection~\ref{sec::angular_averages} yields
%    \begin{equation*}
%        V(r,1)=12\int_0^{+\infty}\int_0^{+\infty}
%        w^3z^3 C_r(w,z)\sgn(A(w,z))\,\d z\,\d w.
%    \end{equation*}
%    Proceeding as in Subsection~\ref{sec::recover_sphere},
%    with $\sgn(A(w,z))$ in place of $g(\kappa A(w,z))$, we obtain
%    \begin{equation}\label{eq::unit_level_disk}
%    	S(r,1)=\frac{24}{\pi r^6}\iint_{D_r} w^2z^3\sqrt{m(2-m)}\,\sgn\bigl( A(w,z)\bigr)\,\d z\,\d w.
%    \end{equation}

    % ————————————————————————————————————————
    % Positivity on each semicircle of given radius
    % ————————————————————————————————————————

    \section{Positivity on each semicircle of given small radius}\label{sec::truncation}
    
    In this section, we prove that the integral in Lemma~\ref{lemma::sphere_half_disk} is positive for all $r\in(0,1]$.
    To this end, we decompose the half-disk $D_r$ into semicircles centered at $(1,0)$ and show that each of them gives a positive contribution. We then obtain the quantitative estimate of Theorem~\ref{th::spherical_imbalance} for small radii.

    \subsection{Reduction to semicircles}\label{sec::semicircles}

    Let $r\in(0,1]$ and $d\in(0,1)$. For each $\ell\in(0,1)$, we parametrize the semicircle of radius $h\coloneq r\ell$ by
    \begin{equation*}
        (w,z)=(1+hx,h\sqrt{1-x^2}),\qquad x\in(-1,1).
    \end{equation*}
    We set
    \begin{align*}
        &p(x)\coloneq (1-x^2)(1+hx)^{\frac{3}{2}},\\
        &\omega_{r,\ell}(x)\coloneq \sqrt{1-\frac{r^2(1-\ell^2)}{4(1+hx)}},\\
        \text{and}\quad&A_h(x)\coloneq A(1+hx,h\sqrt{1-x^2}).
    \end{align*}
    Our aim is to show that
    \begin{equation} \label{eq::sphere_semicircles}
        S(r,d)=\frac{24}{\pi}\int_0^1\ell^4\sqrt{1-\ell^2} \int_{-1}^1 p(x)\omega_{r,\ell}(x)g(\kappa A_h(x))\,\d x\,\d \ell,
    \end{equation}
    and that
    \begin{equation} \label{eq::truncation_pos_claim}
        \int_{-1}^1 p(x)\omega_{r,\ell}(x)g(\kappa A_h(x))\,\d x >0,\quad\text{ for all $\ell\in(0,1)$.}
    \end{equation}
    From this, $S(r,d)>0$ readily follows.

    The key point is that replacing $\omega_{r,\ell}(x)$ by its value at the zero of $A_h$ can only decrease the integral in~\eqref{eq::truncation_pos_claim}.

    \begin{lemma}\label{lemma::semicircles}
        Let $r\in(0,1]$ and $d\in(0,1)$. Then~\eqref{eq::sphere_semicircles} holds.
        Moreover, for every $\ell\in(0,1)$, the function $\omega_{r,\ell}$ is positive and increasing on $(-1,1)$ and $A_h:(-1,1)\to\R$ is a strictly increasing bijection.
        Thus, for $x_0\coloneq A_h^{-1}(0)$ and every $x\in(-1,1)$, we have
        \begin{equation}\label{eq::weight_comparison}
            \omega_{r,\ell}(x)g(\kappa A_h(x))\geq \omega_{r,\ell}(x_0)g(\kappa A_h(x)).
        \end{equation}
    \end{lemma}
    \begin{proof}
        \textit{Step 1. Integration over semicircles.}
        In~\eqref{eq::sphere_half_disk}, we set
        \begin{equation*}
            \ell\coloneq\frac{\sqrt{(w-1)^2+z^2}}r\in(0,1),\qquad
            h\coloneq r\ell\in(0,r)\qquad\text{and}\qquad
            x\coloneq\frac{w-1}{h}\in(-1,1).
        \end{equation*}
        We observe that the transformation $\mathcal{T}:(\ell,x)\mapsto(w,z)$ satisfies
        \begin{equation}
            | \det J \mathcal{T}| = \frac{r^2\ell}{\sqrt{1-x^2}}.
        \end{equation}
        Since
        \begin{equation*}
            m= \frac{r^2-(w-1)^2-z^2}{2w} = \frac{r^2(1-\ell^2)}{2w},
        \end{equation*}
        we have
        \begin{equation*}
            \sqrt{m(2-m)}=r\sqrt{\frac{1-\ell^2}{w}}\,\omega_{r,\ell}(x).
        \end{equation*}
        Substituting these identities into~\eqref{eq::sphere_half_disk} gives~\eqref{eq::sphere_semicircles}.

        \smallskip
        \noindent\textit{Step 2. Monotonicity of $\omega_{r,\ell}$ and $A_h$.}
        Since $1+hx\geq1-\ell$, we have
        \begin{equation*}
            \frac{r^2(1-\ell^2)}{4(1+hx)} \leq \frac{1+\ell}{4}<\frac{1}{2}.
        \end{equation*}
        Moreover, $\frac{r^2(1-\ell^2)}{4(1+hx)}$ is decreasing in $x$, so
        \begin{equation}\label{eq::omega_monotonicity}
            \text{$\omega_{r,\ell}$ is positive and increasing on $(-1,1)$.}
        \end{equation}

        We now show that
        \begin{equation}\label{eq::claim_A_h}
            \text{$A_h$ is strictly increasing on $(-1,1)$ and $A_h\left((-1,1)\right)=\R$.}
        \end{equation}

        To this end, since $w=1+hx$ and $z=h\sqrt{1-x^2}$, we have
        \begin{align}
            &w^2+z^2=1+2hx+h^2\\
            \text{and}\quad&w^2-z^2=2hxw+1-h^2.
        \end{align}

        We define
        \begin{equation}\label{eq::regular_B}
            \begin{split}
                &B(x)\coloneq\sqrt{1-x^2}\,A_h(x) =\frac{1}{2hw}\left(w^2-z^2-\frac{1}{w^2+z^2}\right)\\
                &\qquad=x+\frac{1}{2hw}\left(1-h^2-\frac{1}{1+2hx+h^2}\right) =x+\frac{2x(1-h^2)-h^3}{2w(1+2hx+h^2)}.
            \end{split}
        \end{equation}
        Since $w\geq1-h>0$ and $1+2hx+h^2\geq(1-h)^2$, $B$ extends smoothly to $[-1,1]$.
        Moreover, differentiating $B$ with respect to $x$ gives
        \begin{equation*}
            B'(x)=1+\frac{1}{2w^2}\left(\frac{1}{1+2hx+h^2}-(1-h^2)\right)
            +\frac{1}{w(1+2hx+h^2)^2}.
        \end{equation*}

        We observe that, for $x\leq0$, we have
        \begin{equation}
                B'(x) \geq 1+ \frac{1}{2w^2}\left(\frac{1}{1+2hx+h^2}-(1-h^2)\right) \geq 1+ \frac{1}{2w^2}\frac{h^4}{1+h^2} > 1,
        \end{equation}
        whereas, when $x\geq0$, we find
        \begin{equation}
            B'(x)>1-\frac{1-h^2}{2w^2}\geq\frac{1+h^2}{2} > \frac{1}{2}.
        \end{equation}

        Thus, we have that $B'>\frac12$ on $[-1,1]$, and, by the Fundamental Theorem of Calculus,
        \begin{equation*}
            x\big(B(x)-B(0)\big)=x^2\int_0^1 B'(tx)\,\d t\geq\frac{x^2}{2}.
        \end{equation*}
        Since $|B(0)|=\frac{h^3}{2(1+h^2)}<\frac14$, differentiating
        $A_h(x)=\frac{B(x)}{\sqrt{1-x^2}}$ yields
        \begin{equation*}
            (1-x^2)^{\frac32}A_h'(x)
            =(1-x^2)B'(x)+xB(x)
            \geq\frac{1-x^2}{2}+\frac{x^2}{2}+xB(0)>\frac14.
        \end{equation*}
        Moreover, $B(-1)\leq B(0)-\frac12<0<B(0)+\frac12\leq B(1)$. Therefore,
        \begin{equation*}
            \lim_{x\to-1^+}A_h(x)=-\infty\quad\text{and}\quad
            \lim_{x\to1^-}A_h(x)=+\infty.
        \end{equation*}
        This, together with the continuity of $A_h$, proves~\eqref{eq::claim_A_h}.

        \smallskip
        \noindent\textit{Step 3. Comparison with the weight at $x_0$.}
        Since $g$ is odd and nondecreasing, by~\eqref{eq::claim_A_h} we have that
        \begin{equation*}
            g(\kappa A_h(x))
            \begin{cases}
                \leq0,\quad&\text{in }(-1,x_0),\\
                \geq0,\quad&\text{in }(x_0,+1).
            \end{cases}
        \end{equation*}
        Therefore, by~\eqref{eq::omega_monotonicity}, we obtain~\eqref{eq::weight_comparison}, as desired.
    \end{proof}

    \subsection{Positivity of the truncated integral}\label{sec::truncated_integral}

    By Lemma~\ref{lemma::semicircles}, it suffices to prove~\eqref{eq::truncation_pos_claim} with $\omega_{r,\ell}(x)$ replaced by $1$. To this end, we express $g(\kappa A_h(x))$ as a positive superposition of truncated linear functions.
    For $\tau\geq0$ we define the symmetric truncation at levels $\pm\tau$ by
    \begin{equation*}
        \TT_\tau(y)\coloneq
        \begin{cases}
            -\tau & \text{if } y<-\tau,\\
            y & \text{if } |y|\leq\tau,\\
            \tau & \text{if } y>\tau.
        \end{cases}
    \end{equation*}
    For each $a\in\R$ we claim that
    \begin{equation} \label{eq::truncation_formula}
        g(\kappa a)=\frac{4\kappa^3}{\pi}\int_0^{\frac{1}{\kappa}}
        \TT_\tau(a)\frac{\tau\,\d \tau}{\sqrt{1-\kappa^2\tau^2}} .
    \end{equation}
    
    First, we observe that both sides of~\eqref{eq::truncation_formula} vanish at $a=0$. Since $\TT_\tau$ is $1$-Lipschitz and the weight is integrable, the Dominated Convergence Theorem gives
    \begin{equation*}
        \begin{split}
            &\frac{\d}{\d a}\left(\frac{4\kappa^3}{\pi}\int_0^{\frac{1}{\kappa}} \TT_\tau(a)\frac{\tau\,\d \tau}{\sqrt{1-\kappa^2\tau^2}}\right)
            =\frac{4\kappa^3}{\pi}\int_0^{\frac{1}{\kappa}} \chi_{\{\tau>|a|\}}\frac{\tau\,\d \tau}{\sqrt{1-\kappa^2\tau^2}}\\
            &\qquad\qquad=\frac{4\kappa}{\pi}\sqrt{(1-\kappa^2a^2)_+} =\frac{\d}{\d a}g(\kappa a).
        \end{split}
    \end{equation*}
    Integrating from $0$ to $a$, we obtain~\eqref{eq::truncation_formula}.
    
    Now, for $\tau\geq0$, let
    \begin{equation*}
        F_h(\tau)\coloneq\int_{-1}^1 p(x)\TT_\tau(A_h(x))\,\d x.
    \end{equation*}
    Combining~\eqref{eq::weight_comparison} with~\eqref{eq::truncation_formula} and using $|\TT_\tau(a)|\leq\tau$, we deduce from Fubini--Tonelli's Theorem that
    \begin{equation*}
        \begin{split}
            &\int_{-1}^1 p(x)\omega_{r,\ell}(x)g(\kappa A_h(x))\,\d x \geq\omega_{r,\ell}(x_0)\int_{-1}^1p(x)g(\kappa A_h(x))\,\d x\\
            &\quad=\omega_{r,\ell}(x_0)\frac{4\kappa^3}{\pi} \int_0^{\frac{1}{\kappa}}F_h(\tau)\frac{\tau\,\d \tau}{\sqrt{1-\kappa^2\tau^2}}.
        \end{split}
    \end{equation*}
    Thus, since $\omega_{r,\ell}(x_0)>0$, the following lemma yields~\eqref{eq::truncation_pos_claim}.
    
    \begin{lemma}\label{lemma::truncated_integral}
        For every $h\in(0,1)$ and every $\tau>0$, we have $F_h(\tau)>0$.
    \end{lemma}
    \begin{proof}
        Let $h\in(0,1)$ and set $a\coloneq\frac{2}{5}$. The proof articulates in $4$ steps.
        
%        For $\tau\leq A_h(a)$ we compare the masses of the two tails to bound
%        $F_h'(\tau)$ from below. For $\tau=A_h(c)\geq A_h(a)$ we use the excess
%        mass of the right tail to compensate for a possible loss on $[-c,c]$.
%        The comparison on this interval requires the value at $c=1$, which
%        explains why we first study the integral without truncation.

        \smallskip
        \noindent\textit{Step 1. Monotonicity of $F_h$.}
        We first show that $F_h$ is
        strictly increasing up to level $A_h(a)$. For $x\geq0$ we have $w\geq h(1+x)$ and
        $1+2hx+h^2=(1-h)^2+2h(1+x)\geq2h(1+x)$. Thus~\eqref{eq::regular_B} gives
        \begin{equation}\label{eq::lower_B}
            B(x)\geq x-\frac{h^3}{2w(1+2hx+h^2)}\geq x-\frac{h}{4(1+x)^2}.
        \end{equation}
        In particular, $B(0)<0<B(\frac{h}{4})$, so $0<x_0<\frac{h}{4}<a$.

        Since $A_h$ is a strictly increasing bijection by Lemma~\ref{lemma::semicircles}, for every $\tau\geq0$ we have
        \begin{equation*}
                F_h(\tau)
                =-\tau\int_{-1}^{A_h^{-1}(-\tau)}p(x)\,\d x
                +\int_{A_h^{-1}(-\tau)}^{A_h^{-1}(\tau)}p(x)A_h(x)\,\d x +\tau\int_{A_h^{-1}(\tau)}^1p(x)\,\d x.
        \end{equation*}
        
        Moreover, $\TT_\tau(y)=\sgn(y)\min\{|y|,\tau\}$, and hence, for every $\varepsilon\neq0$ such that $\tau+\varepsilon\geq0$, we have
        \begin{equation} \label{eq::tau_quot_estimate}
            \left|\frac{\TT_{\tau+\varepsilon}(y)-\TT_\tau(y)}{\varepsilon}\right| \leq\frac{\big|\min\{|y|,\tau+\varepsilon\}-\min\{|y|,\tau\}\big|} {|\varepsilon|}\leq1.
        \end{equation}
        Besides, for $\tau>0$,
        \begin{equation*}
            \partial_\tau\TT_\tau(A_h(x))=
            \begin{cases}
                -1 & \text{if } x<A_h^{-1}(-\tau),\\
                0 & \text{if } A_h^{-1}(-\tau)<x<A_h^{-1}(\tau),\\
                1 & \text{if } x>A_h^{-1}(\tau).
            \end{cases}
        \end{equation*}

        Since $p(x)\in L^1(-1,1)$, by~\eqref{eq::tau_quot_estimate} and the Dominated Convergence Theorem, we infer that
        \begin{equation*}
            F_h'(\tau)=\int_{-1}^1 p(x)\partial_\tau\TT_\tau(A_h(x))\,\d x
            =\int_{A_h^{-1}(\tau)}^1p(x)\,\d x-\int_{-1}^{A_h^{-1}(-\tau)}p(x)\,\d x.
        \end{equation*}
        Moreover, at $\tau=0$, since $\frac{\TT_\varepsilon(A_h(t))}{\varepsilon}
        \to\sgn(A_h(t))$ as $\varepsilon\searrow0$, the Dominated Convergence Theorem gives
        \begin{equation*}
        	F_h'(0)\coloneq\lim_{\varepsilon\searrow0}
        	\frac{F_h(\varepsilon)-F_h(0)}{\varepsilon}
        	=\int_{x_0}^1p(t)\,\d t-\int_{-1}^{x_0}p(t)\,\d t.
        \end{equation*}
        
        Since $F_h(0)=0$, it suffices to prove that $F_h'(\tau)>0$
        for every $\tau\in(0,A_h(a)]$.
        Let $\tau\in[0,A_h(a)]$ and set $x\coloneq A_h^{-1}(\tau)\in[x_0,a]$.
        We claim that
		\begin{equation}\label{eq::reflected_tails}
			\begin{split}
				&F_h'(\tau) \geq\int_x^1p(t)\,\d t-\int_{-1}^{\frac h2-x}p(t)\,\d t\\
				&\qquad=\int_x^1p(t)\,\d t-\int_{-1}^{-x}p(t)\,\d t -\int_{-x}^{\frac h2-x}p(t)\,\d t\\
				&\qquad=\int_x^1[p(t)-p(-t)]\,\d t-\int_{-x}^{\frac h2-x}p(t)\,\d t \eqcolon \mathcal{I}_1-\mathcal{I}_2.
			\end{split}
		\end{equation}
		
        Since $p\geq0$, the first inequality in~\eqref{eq::reflected_tails} follows once we show that
        \begin{equation}\label{eq::reflected_levels}
            A_h^{-1}(-\tau)\leq\frac h2-x.
        \end{equation}

        By monotonicity of $A_h$,~\eqref{eq::reflected_levels} is equivalent to
        \begin{equation} \label{eq::reflected_levels2}
            A_h\left(\frac h2-x\right)\geq-\tau=-A_h(x).
        \end{equation}
        If $x\leq\frac h4$, then $A_h^{-1}(-\tau)\leq x\leq\frac h2-x$, and~\eqref{eq::reflected_levels} follows.
        Otherwise, $\left|\frac h2-x\right|\leq x$ and
        \begin{equation*}
            \sqrt{1-\left(\frac h2-x\right)^2}
            \left[A_h\left(\frac h2-x\right)+\tau\right]
            \geq B\left(\frac h2-x\right)+B(x).
        \end{equation*}
        Hence, to prove~\eqref{eq::reflected_levels2}, it suffices to show that
        \begin{equation} \label{eq::reflected_levels3}
        	B\left(\frac h2-x\right)+B(x) >0.
        \end{equation}

        Recalling~\eqref{eq::regular_B}, we have that
        \begin{equation}\label{eq::reflected_levels4}
            B(x)+B\left(\frac h2-x\right)
            =\frac{h\,N_h(x)}
            {2(1+hx)\left(1+\frac{h^2}{2}-hx\right)
            (1+2hx+h^2)(1-2hx+2h^2)},
        \end{equation}
        where
        \begin{equation*}
            \begin{split}
                N_h(x) &\coloneq 2-12x^2+h^2\left(\frac32-h^2\right)+h^2x^2+4h^4x^4\\
                &\qquad+hx\left(6-\frac{h^2}{2}-h^3x(3+h^2)\right)
                +h^5x\left(\frac32-4x^2+h^2\right).
            \end{split}
        \end{equation*}
        Since $0<h<1$ and $0<x\leq\frac25$, the denominator in~\eqref{eq::reflected_levels4} is positive. Moreover, we have that
        \begin{equation}
            \begin{split}
            	&6-\frac{h^2}{2}-h^3x(3+h^2)>6-\frac12-4>0\\
            	\text{and}\quad &\frac32-4x^2+h^2>\frac32-1>0.
            \end{split}
        \end{equation}
        Hence 
        \begin{equation}
        	N_h(x)>2-12x^2\geq\frac{2}{25}>0,
        \end{equation}
        proving~\eqref{eq::reflected_levels3}. Thus $A_h\left(\frac h2-x\right)\geq-\tau$, proving~\eqref{eq::reflected_levels2}.

        We now estimate $\mathcal{I}_1$ and $\mathcal{I}_2$ in~\eqref{eq::reflected_tails},
        \begin{equation*}
            \mathcal{I}_1\coloneq\int_x^1[p(t)-p(-t)]\,\d t
            \qquad\text{and}\qquad
            \mathcal{I}_2\coloneq\int_{-x}^{\frac h2-x}p(t)\,\d t.
        \end{equation*}

        For $t\in[0,1]$, concavity of the square root gives, for all $s\in[-1,1]$,
        \begin{equation*}
            \sqrt{1+hts}\geq1-ht+ht\sqrt{1+s}.
        \end{equation*}
        Thus,
        \begin{equation}\label{eq::weight_difference}
            \begin{split}
                &p(t)-p(-t) =\frac32(1-t^2)\int_{-ht}^{ht}\sqrt{1+u}\,\d u =\frac32 ht(1-t^2)\int_{-1}^1\sqrt{1+hts}\,\d s\\
                &\qquad\qquad\geq ht(1-t^2)\big(3(1-ht)+2\sqrt2\,ht\big) \geq ht(1-t^2)\left(3-\frac h5\right),
            \end{split}
        \end{equation}
        where we used $2\sqrt2>\frac{14}{5}$.
        Integrating over $[x,1]$, we obtain
        \begin{equation}\label{eq::estimate_I1}
            \mathcal{I}_1\geq h\left(3-\frac h5\right)\int_x^1t(1-t^2)\,\d t
            =h\left(\frac34-\frac h{20}\right)(1-x^2)^2.
        \end{equation}

        On $[-x,\frac h2-x]$ we have $ht\geq-a$ and $t^2\geq h^2t^2$.
        We claim that
        \begin{equation*}
            p(t)\leq(1-ht)(1+ht)^{\frac52}\leq1+\frac32ht.
        \end{equation*}
        Indeed,
        \begin{equation*}
            \frac{\d^2}{\d t^2}\left[(1-ht)(1+ht)^{\frac52}-1-\frac32ht\right]
            =-\frac54h^2(1+7ht)\sqrt{1+ht}.
        \end{equation*}
        For $ht\geq-\frac17$ the difference is concave and both its value
        and its derivative vanish at $t=0$. For $-a\leq ht\leq-\frac17$
        it is convex, so it remains to check $ht=-a$. Squaring gives
        \begin{equation*}
            (1+a)^2(1-a)^5=\frac{7^2\,3^5}{5^7}
            <\frac4{25}=\left(1-\frac32a\right)^2.
        \end{equation*}
        Consequently,
        \begin{equation}\label{eq::estimate_I2}
            \mathcal{I}_2\leq\int_{-x}^{\frac h2-x}\left(1+\frac32ht\right)\,\d t
            =\frac h2+\frac{3h^2}{4}\left(\frac h4-x\right).
        \end{equation}

        Combining~\eqref{eq::estimate_I1} and~\eqref{eq::estimate_I2}, we obtain
        \begin{equation*}
            \frac{F_h'(\tau)}{h}\geq\frac{\mathcal{I}_1-\mathcal{I}_2}{h}\geq G_h(x),
        \end{equation*}
        where
        \begin{equation*}
            G_h(t)\coloneq\left(\frac34-\frac h{20}\right)(1-t^2)^2
            -\frac12-\frac{3h}{4}\left(\frac h4-t\right).
        \end{equation*}

        The function $G_h$ is strictly concave on $[0,a]$, since
        \begin{equation*}
            G_h''(t)=\left(\frac34-\frac{h}{20}\right)(12t^2-4)
            \leq\left(\frac34-\frac{h}{20}\right)(12a^2-4)<0.
        \end{equation*}
        At the endpoints we have
        \begin{align*}
            &G_h(0)=\frac{1}{4}-\frac{h}{20}-\frac{3h^2}{16} \geq\frac{1}{80}\\
            \text{and}\quad&G_h(a)=\left(\frac{3}{4}-\frac{h}{20}\right)\left(\frac{21}{25}\right)^2-\frac{1}{2}+\frac{3h}{4}\left(\frac{2}{5}-\frac{h}{4}\right)>\frac{1}{80}.
        \end{align*}
        For $\tau\in[0,A_h(a)]$ we have $0<x_0\leq A_h^{-1}(\tau)\leq a$. Hence, by concavity,
        \begin{equation*}
            \frac{F_h'(\tau)}{h}\geq G_h(A_h^{-1}(\tau))
            \geq\min\{G_h(0),G_h(a)\}\geq\frac{1}{80}.
        \end{equation*}
        Integrating over $(0,\tau)$ and using $F_h(0)=0$, we conclude that, for all $\tau\in[0,A_h(a)]$,
        \begin{equation}\label{eq::small_levels}
            F_h'(\tau)\geq\frac{h}{80}
            \qquad\text{and}\qquad F_h(\tau)\geq\frac{h\tau}{80}.
        \end{equation}

        \smallskip
        \noindent\textit{Step 2. Moment of $F_h$.}
        We next prove that 
        \begin{equation} \label{eq::estimate_F_infinity}
        	F_h(\infty)\coloneq\int_{-1}^1p(x)A_h(x)\,\d x>0.
        \end{equation}
        Let 
        \begin{equation} \label{eq::def_R_and_b}
        	R(x)\coloneq1-x^2\quad\text{and}\quad b\coloneq h^2.
        \end{equation}
        Then, recalling~\eqref{eq::regular_B}, we find
        \begin{equation*}
            K(x)\coloneq 2h(1+hx)B(x)
            =1+2hx+b(2x^2-1)-\frac{1}{1+b+2hx}.
        \end{equation*}
        Thus, we have that
        \begin{equation}\label{eq::untruncated_moment}
            2hF_h(\infty)=\int_{-1}^1\sqrt{R(x)}\sqrt{1+hx}\,K(x)\,\d x.
        \end{equation}
        To prove~\eqref{eq::estimate_F_infinity}, we expand $\sqrt{1+hx}$ at $x=0$
        to first order with the exact remainder. Namely, for every $x\in(-1,1)$, we have
        \begin{equation}\label{eq::sqrt_remainder}
            \begin{split}
            	&\sqrt{1+hx}=1+\frac{hx}{2}-E(x),\\
                \text{with}\quad &E(x)\coloneq\frac{h^2x^2}{2(1+\sqrt{1+hx})^2}.
            \end{split}
        \end{equation}
        Substituting~\eqref{eq::sqrt_remainder} into~\eqref{eq::untruncated_moment}, we obtain
        \begin{equation*}
            2hF_h(\infty)=\J_1+\J_2,
        \end{equation*}
        where
        \begin{align*}
            &\J_1\coloneq\int_{-1}^1\sqrt{R(x)}\left(1+\frac{hx}{2}\right)K(x)\,\d x\\
            \text{and}\quad&\J_2\coloneq-\int_{-1}^1\sqrt{R(x)}\,E(x)K(x)\,\d x.
        \end{align*}
        We first show that 
        \begin{equation}\label{eq::claim_0_integral}
            \J_1=0.
        \end{equation}
        To evaluate the rational term, we make the substitution \(x=\cos\theta\). Then, we find
        \begin{equation*}
            \frac{4b(1-x^2)}{1+b+2hx}
            =1+b-2hx-\frac{(1-b)^2}{1+b+2hx}.
        \end{equation*}
        The change of variables $t\coloneq\tan\left(\frac{\theta}{2}\right)$ gives
        \begin{equation*}
            \int_0^\pi\frac{\d \theta}{1+b+2h\cos\theta}
            =2\int_0^\infty\frac{\d t}{(1+h)^2+(1-h)^2t^2}
            =\frac{\pi}{1-b}.
        \end{equation*}
        Consequently,
        \begin{equation*}
            \int_{-1}^1\frac{\sqrt{R(x)}}{1+b+2hx}\,\d x
            =\int_0^\pi\frac{\sin^2\theta}{1+b+2h\cos\theta}\,\d \theta
            =\frac{\pi}{4b}\big(1+b-(1-b)\big)=\frac{\pi}{2}.
        \end{equation*}
        
        On this account, recalling that $\sqrt{R(x)}=\frac{\pi}{2}\sigma_3(x)$ and using the moments in~\eqref{eq::moments}, we obtain
        \begin{equation*}
            \begin{split}
                &\int_{-1}^1\sqrt{R(x)}K(x)\,\d x =(1-b)\frac{\pi}{2}+2b\frac{\pi}{8}-\frac{\pi}{2}=-\frac{\pi b}{4}\\
                \text{and}\quad&\int_{-1}^1x\sqrt{R(x)}K(x)\,\d x =2h\frac{\pi}{8}-\frac{1}{2h}\left(\frac{\pi}{2}-(1+b)\frac{\pi}{2}\right) =\frac{\pi h}{2}.
            \end{split}
        \end{equation*}
        Since $b=h^2$, we conclude that
        \begin{equation*}
            \J_1=-\frac{\pi h^2}{4}+\frac h2\frac{\pi h}{2}=0,
        \end{equation*}
        proving~\eqref{eq::claim_0_integral}.

        It remains to prove that $\J_2>0$. Since $R$ is even, the substitution
        $x\mapsto-x$ on $(-1,0)$ gives
        \begin{equation*}
            \begin{split}
                \J_2&=-\int_0^1\sqrt{R(x)}\big[E(x)K(x)+E(-x)K(-x)\big]\,\d x\\
                &=-\int_0^1\sqrt{R(x)}
                \Big[E(x)\big(K(x)+K(-x)\big)+\big(E(-x)-E(x)\big)K(-x)\Big]\,\d x.
            \end{split}
        \end{equation*}
        For $x\in(0,1)$, we have $K(-x)=2h(1-hx)B(-x)<0$ and
        \begin{equation*}
            E(-x)=\frac{h^2x^2}{2(1+\sqrt{1-hx})^2}
            >\frac{h^2x^2}{2(1+\sqrt{1+hx})^2}=E(x)>0.
        \end{equation*}
        Thus it suffices to show that $K(x)+K(-x)\leq0$.
        Setting $y\coloneq1-2x^2$, we obtain
        \begin{equation*}
            \frac{K(x)+K(-x)}{2}
            =1-by-\frac{1+b}{1+2by+b^2}
            =-b\,\frac{(1-b)(1-(1+b)y)+2by^2}{1+2by+b^2}.
        \end{equation*}
        For $y\leq\frac12$, we have $1-(1+b)y\geq\frac{1-b}{2}>0$.
        For $y\in(\frac12,1)$, we have
        \begin{equation*}
            (1-b)(1-(1+b)y)+2by^2=(1-b)(1-y)+by(2y-1+b)\geq0.
        \end{equation*}
        Since $1+2by+b^2\geq(1-b)^2>0$, we conclude that
        \begin{equation*}
            2hF_h(\infty)=\J_1+\J_2=\J_2>0.
        \end{equation*}

        \smallskip
        \noindent\textit{Step 3. Tail compensation.}
        It remains to consider $\tau\geq A_h(a)$.
        Write $\tau=A_h(c)$ with $c\in[a,1)$.
        By the monotonicity of $A_h$, we have that
        \begin{equation*}
            \TT_\tau(A_h(x))
            \begin{cases}
            	\geq A_h(x)\quad&\text{if }-c\leq x\leq c,\\
            	=\tau\quad&\text{if }c\leq x<1.
            \end{cases} 
        \end{equation*}
        
        By~\eqref{eq::weight_difference}, we infer that
        \begin{equation*}
            \int_c^1[p(x)-p(-x)]\,\d x
            \geq\frac{14h}{5}\int_c^1x(1-x^2)\,\d x=\frac{7h}{10}R(c)^2,
        \end{equation*}
        where $R$ is as in~\eqref{eq::def_R_and_b}.
        
        Since $\TT_\tau\geq-\tau$, we also obtain
        \begin{equation*}
            \begin{split}
                &F_h(\tau)=\int_{-c}^c p(x)\TT_\tau(A_h(x))\,\d x +\int_c^1\big[p(x)\TT_\tau(A_h(x)) +p(-x)\TT_\tau(A_h(-x))\big]\,\d x\\
                &\qquad\geq\int_{-c}^c p(x)A_h(x)\,\d x +\tau\int_c^1[p(x)-p(-x)]\,\d x\\
                &\qquad\geq\int_{-c}^c p(x)A_h(x)\,\d x +\frac7{10}hR(c)^2A_h(c).
            \end{split}
        \end{equation*}

        For each $c\in[0,1]$, we introduce the normalized integral
        \begin{equation}
        	I_h(c)\coloneq\frac{1+h^2}{h^3}\int_{-c}^c p(x)A_h(x)\,\d x .
        \end{equation}
        Thus, for $c\in[a,1)$, we deduce that
        \begin{equation}\label{eq::normalized_truncation}
        	\begin{split}
        		&\frac{1+h^2}{h^3}F_h(A_h(c)) \geq I_h(c)+\frac7{10}\frac{1+h^2}{h^2}R(c)^2 A_h(c)\\
        		&\qquad = I_h(c)+\frac7{10}\frac{1+h^2}{h^2}R(c)^{\frac{3}{2}}B(c).
        	\end{split}
        \end{equation}

        \smallskip
        \noindent\textit{Step 4. A lower bound for $I_h(c)$.}
        We claim that
        \begin{equation}\label{eq::central_comparison}
            I_h(c)\geq-cR(c)^{\frac32}\left(1-\frac{c^2}{2}\right),
        \end{equation}
        for all $c\in[0,1]$.
        
        Set
        \begin{equation*}
            L(c)\coloneq I_h(c)+cR(c)^{\frac{3}{2}}\left(1-\frac{c^2}{2}\right).
        \end{equation*}
        By Step 2,
        \begin{equation*}
            L(0)=0\quad\text{and}\quad L(1)=\frac{1+h^2}{h^3}F_h(\infty)>0.
        \end{equation*}
        Hence, to prove~\eqref{eq::central_comparison}, it suffices to show that
        \begin{equation} \label{eq::L_condition_zeros}
        	\text{$L'$ is positive near $0$ and has at most one zero in $(0,1)$.}
        \end{equation}
        
        For $|t|\leq h$, let also 
        \begin{equation*}
            H(t)\coloneq\sqrt{1-t}\left(1-b-2t+2t^2-\frac{1}{1+b-2t}\right).
        \end{equation*}
        Since $1+b-2t\geq(1-h)^2>0$, $H$ is smooth on $[-h,h]$.
        By the definition of $K$ in Step 2,
        \begin{equation*}
            2hp(x)A_h(x)=\sqrt{R(x)}\sqrt{1+hx}\,K(x)=\sqrt{R(x)}H(-hx).
        \end{equation*}
        Differentiating $L$ and using $R(c)=1-c^2$, we obtain for $c\in(0,1)$
        \begin{equation*}
            \begin{split}
                \frac{L'(c)}{\sqrt{R(c)}}
                &=\frac{I_h'(c)}{\sqrt{R(c)}}
                +(1-4c^2)\left(1-\frac{c^2}{2}\right)-c^2R(c)\\
                &=\frac{1+b}{h^3}\frac{p(c)A_h(c)+p(-c)A_h(-c)}{\sqrt{R(c)}}
                +1-\frac{11}{2}c^2+3c^4\\
                &=\frac{1+b}{2b^2}\big(H(hc)+H(-hc)\big)
                +1-\frac{11}{2}c^2+3c^4\eqcolon P(c).
            \end{split}
        \end{equation*}
        Notice that, by definition, $P$ is a smooth even function on $(-1,1)$. Moreover, since
        \begin{equation*}
            H(0)=-\frac{b^2}{1+b}\quad\text{and}\quad
            H''(0)=6+\frac{b^2}{4(1+b)}+\frac{2}{(1+b)^2}-\frac{8}{(1+b)^3},
        \end{equation*}
        we have $P(0)=P'(0)=0$ and
        \begin{equation*}
            \frac{P''(0)}{2}
            =\frac{1+b}{2b}H''(0)-\frac{11}{2}
            =\frac{7+3b}{(1+b)^2}+\frac b8-\frac52
            \geq\frac{5}{1+b}+\frac b8-\frac52>0.
        \end{equation*}
        Thus $P(c)>0$ for all sufficiently small $c>0$.

        To prove that there exists at most one $\overline{c}$ such that $P(\overline{c})=0$ (and hence such that $L'(\overline{c})=0$), we write
        \begin{equation*}
            H(t)=(1-b)\sqrt{1-t}-2(1-t)^{\frac32}+2(1-t)^{\frac52}
            -\frac{1}{2\sqrt{1-t}}\left(1+\frac{1-b}{1+b-2t}\right).
        \end{equation*}
        For $\alpha\in\{\frac12,\frac32,\frac52\}$, notice that 
        \begin{equation*}
            \frac{\d^6}{\d t^6}(1-t)^\alpha
            =(1-t)^{\alpha-6}\prod_{j=0}^5(\alpha-j).
        \end{equation*}
        Therefore, by the product rule, $H^{(6)}(t)<0$ in $[-h,h]$, and hence
        \begin{equation*}
            P^{(6)}(c)=\frac{(1+b)h^6}{2b^2}
            \big(H^{(6)}(hc)+H^{(6)}(-hc)\big)<0.
        \end{equation*}

        Arguing by contradiction, suppose now that $P(c_1)=P(c_2)=0$ for some $0<c_1<c_2<1$, and set
        \begin{equation*}
            Q(c)\coloneq P(c)-\frac{P''(0)}{2c_1^2c_2^2}
            c^2(c^2-c_1^2)(c^2-c_2^2).
        \end{equation*}
        By construction, we have that
        \begin{equation*}
            Q(\pm c_1)=Q(\pm c_2)=0\quad\text{and}\quad
            Q(0)=Q'(0)=Q''(0)=0.
        \end{equation*}
        Thus, by applying Rolle's Theorem six times, we infer that there exists $\overline{c}$ such that $Q^{(6)}(\overline{c})=0$, against
        \begin{equation*}
            Q^{(6)}(c)=P^{(6)}(c)-\frac{6!\,P''(0)}{2c_1^2c_2^2}<0.
        \end{equation*}
        
        Thus, $L'(c)=\sqrt{R(c)}P(c)$ satisfies~\eqref{eq::L_condition_zeros}. %is positive near zero and has at most one zero in $(0,1)$. 
        By continuity, either $L'$ is nonnegative throughout $(0,1)$, or there exists a unique $\overline{c}$ such that
        \begin{equation}
        	L'(c)
        	\begin{cases}
        		\geq 0\quad&\text{for }c\in(0,\overline{c}),\\
        		\\
        		\leq 0\quad&\text{for }c\in(\overline{c},1).
        	\end{cases}
        \end{equation}
        
        In either case,
        \begin{equation*}
            L(c)\geq\min\{L(0),L(1)\}=0,
        \end{equation*}
        for all $c\in[0,1]$, proving~\eqref{eq::central_comparison}.

        Finally, since $4a(1+a)^2>3$, by~\eqref{eq::lower_B}, for $x\in[a,1)$ we have
        \begin{equation} \label{eq::estimate_B_x}
            \frac{B(x)}{x}\geq1-\frac{1}{4a(1+a)^2}\geq\frac{2}{3}.
        \end{equation}
        Plugging~\eqref{eq::central_comparison} and~\eqref{eq::estimate_B_x} into~\eqref{eq::normalized_truncation} and using $\frac{1+h^2}{h^2}\geq2$, we conclude that
        \begin{equation*}
            \frac{1+h^2}{h^3}F_h(A_h(c))
            \geq cR(c)^{\frac{3}{2}}
            \left(\frac{14}{15}-1+\frac{c^2}{2}\right)>0,
        \end{equation*}
        for all $c\in[\frac{2}{5},1)$.
        
        This and~\eqref{eq::small_levels} yield $F_h(\tau)>0$, for every $\tau>0$, as desired.
    \end{proof}
	
%	\subsection{Positivity of the truncated integral for $d=1$}
%
%    Fix $0<r\leq1$. Applying the change of variables 
%    \begin{align}
%    	&h\coloneq r\ell,\\
%    	&w\coloneq 1+hx,\\
%    	\text{and}\quad&z\coloneq h\sqrt{1-x^2}.
%    \end{align}
%    to~\eqref{eq::unit_level_disk} gives
%    \begin{equation}\label{eq::unit_level_semicircles}
%        S(r,1)=\frac{24}{\pi}\int_0^1\ell^4\sqrt{1-\ell^2}
%        \int_{-1}^1 p(x)\omega_{r,\ell}(x)\sgn(A_h(x))\,\d x\,\d \ell.
%    \end{equation}
%
%    Fix $\ell\in(0,1)$ and recall that $x_0=A_h^{-1}(0)$.
%    Since $F_h(0)=0$, $|\TT_\tau(y)|\leq\tau$, and
%    \begin{equation}
%    	\lim_{\tau\searrow0}\frac{\TT_\tau(y)}{\tau}=\sgn(y),
%    \end{equation}
%    the Dominated Convergence Theorem and~\eqref{eq::small_levels} yield
%    \begin{equation*}
%        \int_{-1}^1 p(x)\sgn(A_h(x))\,\d x
%        =\lim_{\tau\searrow0}\int_{-1}^1p(x)\frac{\TT_\tau(A_h(x))}{\tau}\,\d x
%        =F_h'(0+)\geq\frac{h}{80}.
%    \end{equation*}
%    By~\eqref{eq::omega_monotonicity} and~\eqref{eq::claim_A_h}, we obtain
%    \begin{equation*}
%        \big(\omega_{r,\ell}(x)-\omega_{r,\ell}(x_0)\big)\sgn(A_h(x))\geq0
%        \qquad\text{for all }x\in(-1,1).
%    \end{equation*}
%    Hence,
%    \begin{equation*}
%            \int_{-1}^1 p(x)\omega_{r,\ell}(x)\sgn(A_h(x))\,\d x \geq\omega_{r,\ell}(x_0)F_h'(0+) \geq\frac{r\ell}{80}\,\omega_{r,\ell}(x_0)>0.
%    \end{equation*}
%    Using this into~\eqref{eq::unit_level_semicircles}, we conclude that $S(r,1)>0$, as desired.

    \subsection{A quantitative estimate for small radii}\label{sec::small_rate}

    The following lemma gives the estimate in Theorem~\ref{th::spherical_imbalance} for small radii.

    \begin{lemma}\label{lemma::small_radii}
        Let $r\in(0,1]$ and $d\in(0,1]$. Then,
        \begin{equation*}
            S(r,d)\geq\frac{13d\, r^3}{5250\pi}+\frac{d^3\, r}{2100\sqrt{2}\,\pi^2}.
        \end{equation*}
    \end{lemma}
    \begin{proof}
        We first consider $d\in(0,1)$. For each $\ell\in(0,1)$, we set
        \begin{equation*}
            h\coloneq r\ell,\quad\omega\coloneq\omega_{r,\ell},\quad\text{and}\quad x_0\coloneq A_h^{-1}(0).
        \end{equation*}

        We split the weight $\omega(x)$ into $\omega(x)-\omega(x_0)$ and $\omega(x_0)$. Thus, by~\eqref{eq::sphere_semicircles}, we have that
        \begin{equation}\label{eq::small_split}
            \begin{split}
                &S(r,d)=\frac{24}{\pi}\int_0^1\ell^4\sqrt{1-\ell^2} \int_{-1}^1p(x)\big(\omega(x)-\omega(x_0)+\omega(x_0)\big)g(\kappa A_h(x))\,\d x\,\d \ell\\
                &\qquad=\frac{24}{\pi}\int_0^1\ell^4\sqrt{1-\ell^2} \big(I_1(\ell)+I_2(\ell)\big)\,\d \ell,
            \end{split}
        \end{equation}
        where
        \begin{equation*}
            \begin{aligned}
                I_1(\ell)&\coloneq\int_{-1}^1p(x)\big(\omega(x)-\omega(x_0)\big)g(\kappa A_h(x))\,\d x\\
                \text{and}\quad I_2(\ell)&\coloneq\omega(x_0)\int_{-1}^1p(x)g(\kappa A_h(x))\,\d x.
            \end{aligned}
        \end{equation*}
        The contributions of $I_1$ and $I_2$ give the terms of order $d\,r^3$ and $d^3\,r$, respectively.

        \smallskip
        \noindent\textit{Step 1. Lower bound for $I_1$.}
        By~\eqref{eq::weight_comparison} in Lemma~\ref{lemma::semicircles}, we have that
        \begin{equation*}
            \big(\omega(x)-\omega(x_0)\big)g(\kappa A_h(x))\geq0\qquad\text{for all }x\in(-1,1).
        \end{equation*}
        Recall that $0<x_0<\frac{h}{4}$ by~\eqref{eq::lower_B}. Moreover,~\eqref{eq::lower_B} also gives
        \begin{equation}
            A_h(x)\geq B(x)\geq x-\frac{1}{4}
        \end{equation}
        for all $x\in[\frac{1}{2},1)$.

        For $x\in[\frac12,1)$, the concavity of $g$ on $[0,1]$, together with
        $g\equiv1$ on $[1,\infty)$ and $\kappa\geq d$, gives
        \begin{equation} \label{eq::estimate_g_I_1}
            g(\kappa A_h(x))\geq\min\{\kappa A_h(x),1\}\geq d\, \left(x-\frac{1}{4}\right).
        \end{equation}
        Moreover, on the same interval, $x-x_0\geq0$, and hence
        \begin{equation} \label{eq::estimate_p_I_1}
            \begin{split}
                &p(x)\big(\omega(x)-\omega(x_0)\big) =\frac{(1-x^2)\sqrt{1+hx}\,r^2(1-\ell^2)h(x-x_0)}{4(1+hx_0)(\omega(x)+\omega(x_0))} \\
                & \qquad \geq \frac{(1-x^2)\sqrt{1+hx}\,r^2(1-\ell^2)h(x-x_0)}{8\left(1+\frac{h^2}{4}\right)}\\
                &\qquad \geq \frac{(1-x^2)\sqrt{1+hx}\,r^2(1-\ell^2)h(x-x_0)}{10}.
            \end{split}
        \end{equation}

        We employ~\eqref{eq::estimate_g_I_1} and~\eqref{eq::estimate_p_I_1}, together with $x-x_0\geq x-\frac{1}{4}$ and $\sqrt{1+hx}\geq1$, to obtain
        \begin{equation}\label{eq::estimate_I_1}
            \begin{split}
                &I_1(\ell)\geq \int_{1/2}^1p(x)\big(\omega(x)-\omega(x_0)\big)g(\kappa A_h(x))\,\d x \\
                &\qquad \geq \frac{d\, r^2(1-\ell^2)h}{10} \int_{\frac{1}{2}}^1(1-x^2)\left(x-\frac{1}{4}\right)^2\,\d x = \frac{13\ell(1-\ell^2)}{3200}d\, r^3.
            \end{split}
        \end{equation}

        \smallskip
        \noindent\textit{Step 2. Lower bound for $I_2$.}
        We recall that $a=\frac25$ and observe that, by~\eqref{eq::estimate_B_x},
        \begin{equation*}
            A_h(a)\geq B(a)\geq\frac{2a}{3}>\frac{1}{4}.
        \end{equation*}
        Therefore, thanks to~\eqref{eq::small_levels} and Lemma~\ref{lemma::truncated_integral}, we deduce
        \begin{equation}
            F_h(\tau)\geq
            \begin{dcases}
                \frac{h\tau}{80}\quad&\text{for }0\leq\tau\leq\frac{1}{4},\\
                \\
                0\quad&\text{otherwise}.
            \end{dcases}
        \end{equation}

        Hence, the truncation formula~\eqref{eq::truncation_formula} gives
        \begin{equation} \label{eq::estimate_pg_I_2}
            \int_{-1}^1p(x)g(\kappa A_h(x))\,\d x
            \geq\frac{4\kappa^3h}{80\pi}\int_0^{\min\{\frac{1}{4},\frac{1}{\kappa}\}}\tau^2\,\d \tau
            =\frac{h}{60\pi}\min\left\{\frac{\kappa^3}{64},1\right\}
            \geq\frac{hd^3}{3840\pi}.
        \end{equation}

        Besides, $x_0>0$ entails that
        \begin{equation} \label{eq::estimate_w_I_2}
            \omega(x_0)\geq\sqrt{1-\frac{r^2}{4}}\geq\frac{1}{\sqrt{2}}.
        \end{equation}

        Thus, by~\eqref{eq::estimate_pg_I_2} and~\eqref{eq::estimate_w_I_2}, we have that
        \begin{equation}\label{eq::estimate_I_2}
            I_2(\ell)\geq \frac{1}{\sqrt{2}}  \int_{-1}^1p(x)g(\kappa A_h(x))\,\d x
            \geq \frac{hd^3}{3840\sqrt{2}\,\pi}.
        \end{equation}

        \smallskip
        \noindent\textit{Step 3. Integration with respect to $\ell$.}
        Substituting~\eqref{eq::estimate_I_1} and~\eqref{eq::estimate_I_2} into~\eqref{eq::small_split}
        and recalling that $h=r\ell$, we obtain
        \begin{equation*}
            \begin{split}
                &S(r,d)\geq\frac{312d\, r^3}{3200\pi}\int_0^1\ell^5(1-\ell^2)^{\frac{3}{2}}\,\d \ell +\frac{24d^3\, r}{3840\sqrt{2}\,\pi^2}\int_0^1\ell^5\sqrt{1-\ell^2}\,\d \ell\\
                &\qquad=\frac{312d\, r^3}{3200\pi}\frac{8}{315} +\frac{24d^3\, r}{3840\sqrt{2}\,\pi^2}\frac{8}{105}
                =\frac{13d\, r^3}{5250\pi}+\frac{d^3\, r}{2100\sqrt{2}\,\pi^2}.
            \end{split}
        \end{equation*}
        The case $d=1$ follows by the continuity of $S$, in view of Lemma~\ref{lemma::spherical_levels}.
    \end{proof}

    % ————————————————————————————————————————
    % The cone and the shell
    % ————————————————————————————————————————

    \section{Estimate of the contribution of the cone and the shell for large radii}\label{sec::cone}
\begin{figure}[htbp]
        \centering
        \begin{tikzpicture}[scale=2.05,>=stealth,font=\small]
            % Section X=X_1 e_1, Y=Y_1 e_1, with d=\frac{3}{5} and r=\frac{3}{2}.
            \coordinate (O) at (0,0);
            \coordinate (P) at ({sqrt(.8)},{sqrt(.2)});
            \coordinate (B) at ($(P)+(-42:1.5)$);
            \begin{scope}
                \clip (-3,-1.65) rectangle (3,2.1);
                \foreach \sign in {-1,1}{
                    \begin{scope}[xscale=\sign]
                        \fill[orange!22] (0,0) -- (2.2,2.2)
                            plot[domain=2.2:-2.2,samples=121,variable=\u]
                            ({sqrt(sqrt(.6+\u*\u*\u*\u))},\u) -- (0,0);
                        \draw[dark_red,thick] plot[domain=-2.2:2.2,samples=121,variable=\u]
                            ({sqrt(sqrt(.6+\u*\u*\u*\u))},\u);
                        \draw[densely dashed,semithick, purple!45!black] (2.2,2.2) -- (0,0) -- (2.2,-2.2);
                    \end{scope}
                }
                \draw[black!55,->] (-1.5,0) -- (2.51,0) node[above right] {$X_1$};
                \draw[black!55,->] (0,-1.32) -- (0,2.12) node[above right=0pt,anchor=north west] {$Y_1$};
                \draw[thick] (P) circle (1.5);
                % The three arcs between consecutive intersections with the two levels.
                \foreach \lo/\hi in {56.34387/57.17032,174.23152/212.82968,275.76848/279.69762}{
                    \draw[orange!75!black,line width=2.5pt] ($(P)+(\lo:1.5)$) arc (\lo:\hi:1.5);
                }
                \draw[black!60] (P) -- (B) node[pos=.37,above right] {$r$};
                \draw[->,semithick] (O) -- ($(O)!1.19!(B)$) node[above] {$\theta$};
                \fill (O) circle (0.8pt) node[above=7pt,xshift=-5pt] {$0$};
                \fill (B) circle (0.8pt) node[below=3pt] {$\nu\theta$};
                \fill (P) circle (0.8pt) node[right=4pt,yshift=3pt] {$p_d$};
                
                \node[dark_red] at (-1.38,1) {$\partial E_d$};
                \node[purple!45!black] at (-1.4,1.7) {$\partial C$};
            \end{scope}
%            \begin{scope}[shift={(3.05,1.42)}]
%                \draw[thick] (0,0)--(.37,0) node[right=4pt] {$\partial B_r(p_d)$};
%                \draw[densely dashed,semithick] (0,-.4)--(.37,-.4) node[right=4pt] {$\Phi=0$};
%                \draw[teal!70!black,thick] (0,-.8)--(.37,-.8) node[right=4pt] {$\Phi=d$};
%                \fill[orange!22] (0,-1.27) rectangle (.37,-1.13);
%                \node[right=4pt] at (.37,-1.2) {$0<\Phi\leq d$};
%                \draw[orange!75!black,line width=2.5pt] (0,-1.6)--(.37,-1.6) node[right=4pt,black] {sphere in the shell};
%            \end{scope}
        \end{tikzpicture}
        \caption{A planar section of the Simons' Cone $C$ and the foliation $E_d$.}
        \label{fig::shell}
    \end{figure}
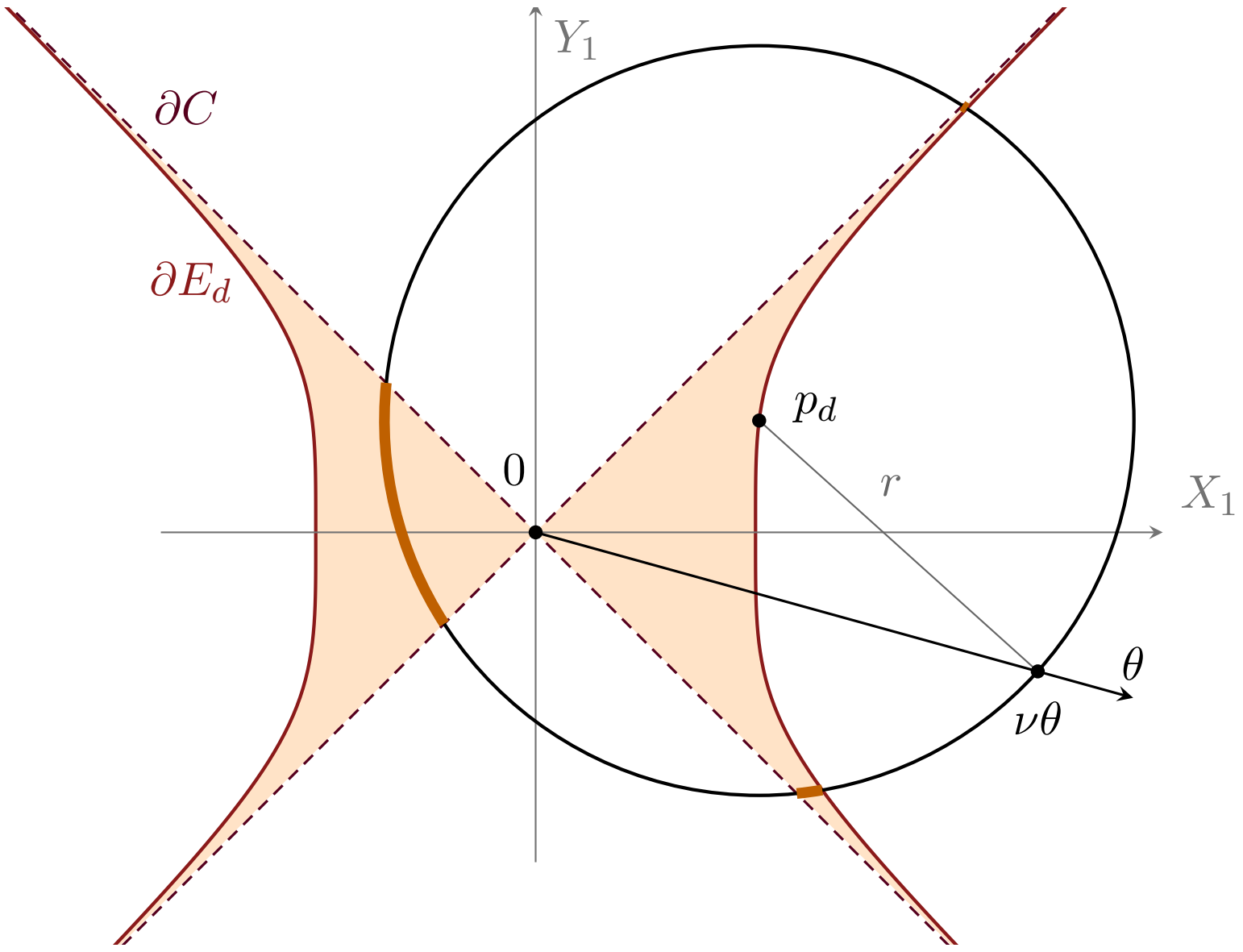

    For $r\geq1$ and $d\in(0,1]$, let $S_C(r,d)$ denote the average of
    $\sgn\Phi$ on $\partial B_r(p_d)$. We denote by $M(r,d)$ the fraction
    of this sphere lying in the shell $\{0<\Phi\leq d\}$ (see Figure~\ref{fig::shell}). Explicitly,
    \begin{equation*}
        M(r,d)\coloneq
        \int_{\S^7}\chi_{\{0<\Phi\leq d\}}(p_d+r\theta)\,\d \omega_7(\theta)
        =\frac{\haus{7}(\partial B_r(p_d)\cap\{0<\Phi\leq d\})}{|\S^7|r^7}.
    \end{equation*}
    By Lemma~\ref{lemma::spherical_levels}, the levels $0$ and $d$ have zero area on $\partial B_r(p_d)$. Hence,
    \begin{equation*}
        \frac{S(r,d)}d=\frac{S_C(r,d)}d-\frac{2M(r,d)}d.
    \end{equation*}
    To lighten the notation, we omit the dependence on $(r,d)$ when no confusion can arise.

    We use polar coordinates centered at the origin and write $y\coloneq\nu\theta$, with
    $\theta\coloneq\Theta(v,\xi,\eta)$ as in Lemma~\ref{lemma::sphere_coordinates} of Appendix~\ref{sec::polar_coordinates}.
    Then $\Phi(y)=\nu^4v$ and, by~\eqref{eq::sphere_coordinates},
    \begin{equation*}
        \begin{split}
        	&\d \omega_7(\theta)=\sigma_7(v)\,\d v\,\d \omega_3(\xi)\,\d \omega_3(\eta),\\
        	\text{where}\quad &\sigma_7(v)\coloneq\frac34(1-v^2)_+.
        \end{split}
    \end{equation*}
    Let also $\sigma_3$ be as in~\eqref{eq::spherical_weight}. 
    
    We stress that the measures $\sigma_3(t)\, \d t$ and $\sigma_7(v)\,\d v$ are obtained as the pushforwards of the normalized measures $\d \omega_3$ and $\d \omega_7$, respectively. Namely, we have
    \begin{equation*}
        (\xi\mapsto e_1\cdot\xi)_\#\omega_3=\sigma_3(t)\,\d t
        \quad\text{and}\quad (\theta\mapsto\Phi(\theta))_\#\omega_7=\sigma_7(v)\,\d v.
    \end{equation*}
    
    Let $\phi\coloneq p_d\cdot\theta=\alpha\xi_1+\beta\eta_1$, with
    $2\alpha=\sqrt{(1+d)(1+v)}$ and $2\beta=\sqrt{(1-d)(1-v)}$.
    For each $v\in[0,1]$ and any bounded measurable function $G$, applying~\eqref{eq::coordinate_weight}
    twice and setting $t=\alpha u+\beta m$ gives
    \begin{equation*}
        \begin{split}
            \iint_{\S^3\times\S^3}G(\alpha\xi_1+\beta\eta_1) \,\d \omega_3(\xi)\,\d \omega_3(\eta) &=\int_{-1}^1\int_{-1}^1G(\alpha u+\beta m)\sigma_3(u)\sigma_3(m)\,\d u\,\d m \\
            &=\int_{-1}^1G(t)p_{d,v}(t)\,\d t,
        \end{split}
    \end{equation*}
    where
    \begin{equation}\label{eq::convolution_density}
        p_{d,v}(t)\coloneq\frac1\alpha\int_{-1}^1 \sigma_3\left(\frac{t-\beta m}{\alpha}\right)\sigma_3(m)\,\d m.
    \end{equation}
    Since $\alpha\geq\frac12$ and $0\leq\sigma_3\leq\frac2\pi$, we have
    \begin{equation}\label{eq::density_bound}
        0\leq p_{d,v}(t)\leq\frac{2}{\pi\alpha}\int_{-1}^1\sigma_3(m)\,\d m
        =\frac{2}{\pi\alpha}\leq\frac4\pi.
    \end{equation}
    For a given $d$, the integrand in~\eqref{eq::convolution_density} is continuous
    in $(v,t)$ and bounded by $\frac4\pi\sigma_3(m)$. Hence, by the Dominated Convergence Theorem,
    \begin{equation}\label{eq::density_continuity}
        \lim_{(v,t)\to(v_0,t_0)}p_{d,v}(t)=p_{d,v_0}(t_0)
        \qquad\text{for every }v_0\in[0,1],\ t_0\in\R.
    \end{equation}

    \subsection{Estimating the contribution of $\frac{2M}{d}$}\label{sec::shell_integral}

    To estimate the contribution of the shell $\{0<\Phi\leq d\}$ in Section~\ref{sec::analytic_large_radii}, we first express $M(r,d)$ in terms of the density $p_{d,v}$ defined in~\eqref{eq::convolution_density}.

    \begin{lemma}\label{lemma::shell_density}
        Let $r\geq1$ and $d\in(0,1]$. Then,
        \begin{equation}\label{eq::claim_shell_density}
            \frac{2r^6M(r,d)}{d}=\frac{2}{d}\int_{r-1}^{r+1}\nu^6 \int_0^{\min\{1,\frac{d}{\nu^4}\}} \sigma_7(v) p_{d,v}\left(\frac{1+\nu^2-r^2}{2\nu}\right)\,\d v\,\d \nu.
        \end{equation}
    \end{lemma}
    \begin{proof}
        \textit{Step 1. The identity for almost every radius.}
        For every $y\in\R^8\setminus\{0\}$, we set
        \begin{equation}
            \nu\coloneq |y|,\quad \theta\coloneq\frac{y}{|y|}\in \S^7,\quad\text{and}\quad v\coloneq\Phi(\theta).
        \end{equation}
        By the homogeneity of $\Phi$, we have
        \begin{equation}
            \Phi(y)=\Phi(\nu\theta)=\nu^4v.
        \end{equation}
        Hence, since $v\leq1$, we have
        \begin{equation}
            0<\Phi(y)\leq d \quad\text{if and only if}\quad 0<v\leq\min\left\{1,\frac{d}{\nu^4}\right\}.
        \end{equation}

        Let $\psi\in C_c((1,+\infty))$ and extend it by zero. Using polar coordinates centered at $p_d$, we obtain
        \begin{equation} \label{eq::M_volume_p_d}
            \begin{split}
                &\int_1^\infty r^7 M(r,d)\psi(r)\,\d r =\int_1^\infty r^7\psi(r)\int_{\S^7} \chi_{\{0<\Phi\leq d\}}(p_d+r\theta)\,\d \omega_7(\theta)\,\d r\\
                &\qquad=\frac{1}{|\S^7|}\int_{\R^8} \chi_{\{0<\Phi\leq d\}}(y)\psi(|y-p_d|)\,\d y.
            \end{split}
        \end{equation}

        Furthermore, using polar coordinates centered at the origin and the density in~\eqref{eq::convolution_density}, we obtain
        \begin{equation}
            \begin{split}
                &\int_1^\infty r^7 M(r,d)\psi(r)\,\d r =\int_0^\infty\nu^7\int_{\S^7} \chi_{\{0<\nu^4v\leq d\}}\psi\left(\sqrt{1+\nu^2-2\nu\phi}\right) \,\d \omega_7(\theta)\,\d \nu\\
                &\qquad=\int_0^\infty\nu^7\int_0^{\min\{1,\frac{d}{\nu^4}\}}\sigma_7(v) \int_{-1}^1\psi\left(\sqrt{1+\nu^2-2\nu t}\right) p_{d,v}(t)\,\d t\,\d v\,\d \nu .
            \end{split}
        \end{equation}
        Thus, the change of variables $r\coloneq\sqrt{1+\nu^2-2\nu t}$, together with Fubini--Tonelli's Theorem, yields
        \begin{equation}
            \begin{split}
                &\int_1^\infty r^7 M(r,d)\, \psi(r)\,\d r \\
                &\qquad=\int_1^\infty r\psi(r)\int_{r-1}^{r+1}\nu^6 \int_0^{\min\{1,\frac{d}{\nu^4}\}}\sigma_7(v) p_{d,v}\left(\frac{1+\nu^2-r^2}{2\nu}\right) \,\d v\,\d \nu\,\d r .
            \end{split}
        \end{equation}
        Since $\psi\in C_c((1,+\infty))$ is arbitrary and $r>1$, we deduce
        \begin{equation}\label{eq::M_volume_0}
            r^6M(r,d) = \int_{r-1}^{r+1}\nu^6 \int_0^{\min\{1,\frac{d}{\nu^4}\}}\sigma_7(v) p_{d,v}\left(\frac{1+\nu^2-r^2}{2\nu}\right) \,\d v\,\d \nu,
        \end{equation}
        for almost every $r>1$. Multiplying~\eqref{eq::M_volume_0} by $\frac{2}{d}$ shows~\eqref{eq::claim_shell_density} for almost every $r>1$.

        \smallskip
        \noindent\textit{Step 2. Extension to every radius $r\geq1$.}
        We show that both sides of~\eqref{eq::claim_shell_density} are continuous at every $r_0\geq1$, with continuity from the right at $r_0=1$. The continuity of $M(\cdot,d)$ follows from Lemma~\ref{lemma::spherical_levels}.

        Furthermore, using the change of variables $s\coloneq\nu-r$ on the right-hand side of~\eqref{eq::claim_shell_density}, we infer
        \begin{equation*}
            \begin{split}
                &\frac{2}{d}\int_{r-1}^{r+1}\nu^6 \int_0^{\min\{1,\frac{d}{\nu^4}\}} \sigma_7(v) p_{d,v}\left(\frac{1+\nu^2-r^2}{2\nu}\right)\,\d v\,\d \nu \\
                &\qquad= \frac{2}{d}\int_{-1}^1\int_0^1 (r+s)^6\chi_{\{(r+s)^4v\leq d\}}\sigma_7(v) p_{d,v}\left(\frac{1+2rs+s^2}{2(r+s)}\right)\,\d v\,\d s.
            \end{split}
        \end{equation*}

        We observe that $r+s>0$ for every $s\in(-1,1)$, even when $r=1$. Hence, by~\eqref{eq::density_continuity}, the factor involving $p_{d,v}$ is continuous in $r$ on $[1,+\infty)$. Also, we have that
        \begin{equation}
            \chi_{\{(r+s)^4v\leq d\}}\longrightarrow\chi_{\{(r_0+s)^4v\leq d\}},\quad\text{as }r\to r_0,
        \end{equation}
        for every $s\in(-1,1)$ and $v\neq\frac{d}{(r_0+s)^4}$, hence for almost every $(s,v)\in(-1,1)\times(0,1)$. Moreover, by~\eqref{eq::density_bound}, for $r\in[1,r_0+1)$,
        \begin{equation*}
            0\leq (r+s)^6\sigma_7(v)p_{d,v}(t) \leq \frac{3}{\pi}(r_0+2)^6.
        \end{equation*}
        Thus, the Dominated Convergence Theorem yields continuity of the right-hand side of~\eqref{eq::claim_shell_density} as well. This proves~\eqref{eq::claim_shell_density} for every $r\geq1$.
    \end{proof}

    \subsection{Estimating the contribution of $\frac{S_C}{d}$}\label{sec::cone_integral}

    We now compute the contribution of the cone to the spherical imbalance. By pairing each direction $\theta$ with $-\theta$, we express $r^6 S_C(r,d)$ in terms of the four moments in~\eqref{eq::cone_moments}, with weight $\sgn(v)$ and $v=\Phi(\theta)$.

    \begin{lemma}\label{lemma::cone_explicit}
        Let $r>1$ and $d\in(0,1]$, and set $\rho\coloneq\sqrt{r^2-1}$. Then,
        \begin{equation}\label{eq::cone_explicit}
            r^6\frac{S_C(r,d)}{d}
            =\frac{9}{8}\rho^4+\frac{15}{8}\rho^2+\frac{3}{4}+\frac{9-5d^2}{128}.
        \end{equation}
    \end{lemma}
    \begin{proof}
        \textit{Step 1. An integral representation of $r^6 S_C(r,d)$.}
        As in the proof of Lemma~\ref{lemma::shell_density}, let $\psi\in C_c((1,+\infty))$ and extend it
        by zero. Taking polar coordinates first about $p_d$ and then about the origin,
        and using $\sgn\Phi(\nu\theta)=\sgn(v)$ for $\nu>0$, we obtain
        \begin{equation*}
            \begin{split}
                &\int_1^\infty r^7S_C(r,d)\psi(r)\,\d r =\frac1{|\S^7|}\int_{\R^8}\sgn(\Phi(y))\psi(|y-p_d|)\,\d y\\
                &\qquad\qquad=\int_{\S^7}\sgn(v)\int_0^\infty\nu^7
                \psi\left(\sqrt{1+\nu^2-2\nu\phi}\right)\,\d \nu\,\d \omega_7(\theta).
            \end{split}
        \end{equation*}
        For each $\theta\in\S^7$, only the part of the ray $\nu\theta$ with $r>1$ contributes, since $\psi$ vanishes for $r\leq1$. For $\nu>0$, we have
        \begin{equation*}
            r^2=1+\nu^2-2\nu\phi>1
            \quad\text{if and only if}\quad \nu>\max\{0,2\phi\}.
        \end{equation*}

        We adopt the change of variable $r\coloneq\sqrt{1+\nu^2-2\nu\phi}$, so that
        \begin{equation*}
            \nu=\phi+\sqrt{\rho^2+\phi^2}
            \qquad\text{and}\qquad
            \d \nu=\frac{r}{\sqrt{\rho^2+\phi^2}}\,\d r.
        \end{equation*}

        Therefore, we find
        \begin{equation*}
            \begin{split}
                &\int_1^\infty r^7 S_C(r,d)\psi(r)\,\d r =\int_{\S^7}\sgn(v)\int_1^\infty
                \frac{\big(\sqrt{\rho^2+\phi^2}+\phi\big)^7}{\sqrt{\rho^2+\phi^2}}r\psi(r)\,\d r\,\d \omega_7(\theta)\\
                &\qquad=\int_1^\infty r\psi(r)\int_{\S^7}
                \sgn(v)\frac{\big(\sqrt{\rho^2+\phi^2}+\phi\big)^7}{\sqrt{\rho^2+\phi^2}}\,\d \omega_7(\theta)\,\d r .
            \end{split}
        \end{equation*}
        Since $\psi(r)$ is arbitrary, we infer that
        \begin{equation} \label{eq::S_C_expression}
            r^6 S_C(r,d)=\int_{\S^7}\sgn(v)\frac{\big(\sqrt{\rho^2+\phi^2}+\phi\big)^7}{\sqrt{\rho^2+\phi^2}}\,\d \omega_7(\theta)
        \end{equation}
        for almost every $r>1$.

        By Lemma~\ref{lemma::spherical_levels}, we have that $S_C$ is continuous in $r$.
        Furthermore, given $R>1$, since $|\phi|\leq1$ and $\rho^2=r^2-1$, for all $r\in(1,R]$ we have
        \begin{equation*}
            \left|\sgn(v)\frac{\big(\sqrt{\rho^2+\phi^2}+\phi\big)^7}{\sqrt{\rho^2+\phi^2}}\right|
            \leq 2^7(\rho^2+\phi^2)^3\leq128r^6\leq128R^6.
        \end{equation*}
        The Dominated Convergence Theorem therefore gives continuity of the right-hand
        side of~\eqref{eq::S_C_expression} on $(1,+\infty)$. Consequently, the identity in~\eqref{eq::S_C_expression} holds for every $r>1$.

        \smallskip
        \noindent\textit{Step 2. Pairing opposite directions.}
        Since $\Phi(-\theta)=\Phi(\theta)$ and $p_d\cdot(-\theta)=-\phi$, averaging~\eqref{eq::S_C_expression} with the identity obtained by the change of variables $\theta\mapsto-\theta$ gives
        \begin{equation} \label{eq::S_C_expression3}
            \begin{split}
                &r^6 S_C(r,d)=\int_{\S^7}\sgn(v)\frac{\big(\sqrt{\rho^2+\phi^2}+\phi\big)^7+\big(\sqrt{\rho^2+\phi^2}-\phi\big)^7}{2\sqrt{\rho^2+\phi^2}} \,\d \omega_7(\theta)\\
                &\qquad=\int_{\S^7}\sgn(v) \left( (\rho^2+\phi^2)^3+21(\rho^2+\phi^2)^2\phi^2+35(\rho^2+\phi^2)\phi^4+7\phi^6\right)\,\d \omega_7(\theta)\\
                &\qquad=\int_{\S^7}\sgn(v) \left( \rho^6+24\rho^4\phi^2+80\rho^2\phi^4+64\phi^6 \right)\,\d \omega_7(\theta).
            \end{split}
        \end{equation}

        Let us define
        \begin{equation}
            J_j\coloneq\int_{\S^7}\sgn(v)\phi^{2j}\,\d \omega_7(\theta),\quad\text{for }j=0,1,2,3.
        \end{equation}
        Thus,~\eqref{eq::S_C_expression3} reads
        \begin{equation}\label{eq::cone_moments}
            r^6 S_C(r,d)=\rho^6J_0+24\rho^4J_1+80\rho^2J_2+64J_3.
        \end{equation}

        \smallskip
        \noindent\textit{Step 3. Computation of the moments.}
        To compute $J_0,\ldots,J_3$ in~\eqref{eq::cone_moments}, we recall that $\phi=\alpha\xi_1+\beta\eta_1$.
        We also recall the moments $m_j$ of $\sigma_3$ given in~\eqref{eq::moments} of Lemma~\ref{lemma::sphere_slicing}.
        For each $v$, the odd powers of either coordinate integrate to zero. Hence
        \begin{equation*}
                P_j(v)\coloneq\iint_{\S^3\times\S^3}(\alpha\xi_1+\beta\eta_1)^{2j} \,\d \omega_3(\xi)\,\d \omega_3(\eta) =\sum_{i=0}^j\binom{2j}{2i}\alpha^{2i}\beta^{2j-2i}m_i m_{j-i}.
        \end{equation*}

        Setting $u\coloneq\alpha^2+\beta^2=\frac{1+d\, v}{2}$ and $w\coloneq\alpha^2\beta^2=\frac{(1-d^2)(1-v^2)}{16}$, we obtain
        \begin{equation*}
            \begin{aligned}
                &P_0=1,\\
                & P_1=\frac{u}{4},\\
                &P_2=\frac{\alpha^4+\beta^4}{8}+\frac{6}{16}\alpha^2\beta^2
                %=\frac{u^2-2w}{8}+\frac{3w}{8}
                =\frac{u^2+w}{8},\\
                \text{and}\quad&P_3=\frac{5}{64}(\alpha^6+\beta^6) +\frac{15}{32}(\alpha^4\beta^2+\alpha^2\beta^4)
                %=\frac{5}{64}(u^3-3uw)+\frac{15}{32}uw
                =\frac{5}{64}(u^3+3uw).
            \end{aligned}
        \end{equation*}
        Since $\sigma_7$ is even, formula~\eqref{eq::sphere_coordinates} yields
        \begin{equation*}
            J_j=\int_0^1\big(P_j(v)-P_j(-v)\big)\sigma_7(v)\,\d v.
        \end{equation*}
        In particular, $J_0=0$. Since $w$ is even and $u(v)-u(-v)=d\, v$,
        \begin{equation*}
            u(v)^3-u(-v)^3=\frac{(1+d\, v)^3-(1-d\, v)^3}{8}
            =\frac{d\, v}{4}(3+d^2\, v^2).
        \end{equation*}
        Hence, we find
        \begin{equation*}
            \begin{split}
                P_1(v)-P_1(-v)&=\frac{d\, v}{4},\\
                P_2(v)-P_2(-v)&=\frac{d\, v}{8},\\
                \text{and}\quad P_3(v)-P_3(-v)&=\frac{5d\, v}{64}\left(\frac{3+d^2\, v^2}{4} +\frac{3(1-d^2)(1-v^2)}{16}\right)\\
                & =\frac{5d\, v}{1024}\big(15-3d^2+(7d^2-3)v^2\big).
            \end{split}
        \end{equation*}
        Since
        \begin{equation*}
            \int_0^1 v^{2j+1}\sigma_7(v)\,\d v
            =\frac34\left(\frac{1}{2j+2}-\frac{1}{2j+4}\right) =
            \begin{cases}
                \frac{3}{16}&j=0,\\
                \frac{1}{16}&j=1,
            \end{cases}
        \end{equation*}
        we obtain
        \begin{align}
                &J_1=\frac d4\frac{3}{16}=\frac{3d}{64},\\
                &J_2=\frac d8\frac{3}{16}=\frac{3d}{128},\\
                \text{and}\quad&J_3=\frac{5d}{1024}\left((15-3d^2)\frac{3}{16}+(7d^2-3)\frac{1}{16}\right)=\frac{5d\, (21-d^2)}{8192}.
        \end{align}

        Substituting into~\eqref{eq::cone_moments} gives
        \begin{equation*}
            \begin{split}
                &r^6\frac{S_C(r,d)}{d} =24\rho^4\frac{3}{64}+80\rho^2\frac{3}{128}+64\frac{5(21-d^2)}{8192}\\
                &\qquad=\frac{9}{8}\rho^4+\frac{15}{8}\rho^2+\frac{3}{4}+\frac{9-5d^2}{128},
            \end{split}
        \end{equation*}
        proving~\eqref{eq::cone_explicit}.
    \end{proof}

    % ————————————————————————————————————————
    % An analytical estimate for every radius at least one
    % ————————————————————————————————————————

    \section{An analytical estimate for large radii}\label{sec::analytic_large_radii}

    In this section, we estimate the shell contribution in Lemma~\ref{lemma::shell_density} and combine it with the cone formula in Lemma~\ref{lemma::cone_explicit} to prove Theorem~\ref{th::spherical_imbalance} for $r\geq1$.

    \begin{prop}\label{prop::large_radii}
        For $r\geq1$ and $d\in(0,1]$, set $\rho\coloneq\sqrt{r^2-1}$. Then
        \begin{equation}\label{eq::large_radii}
            S(r,d)\geq\frac{d}{r^6}
            \left(\frac{9-5d^2}{128}+\frac38 \rho^2-\frac2\pi \rho^3+\frac98 \rho^4\right)
            \geq\frac{d}{32r^2}.
        \end{equation}
    \end{prop}
    \begin{proof}
        Let $r>1$ and $d\in(0,1)$. As in Lemma~\ref{lemma::cone_explicit}, let $\rho=\sqrt{r^2-1}$. Set
        \begin{equation*}
            \begin{split}
            	&\lambda\coloneq\sqrt{1-d^2}\\
            	\text{and}\quad&\tau(\nu)\coloneq\frac{\nu^2-\rho^2}{2\nu},\quad\text{for }\nu>0.
            \end{split}
        \end{equation*}
        Recall from Section~\ref{sec::cone} that $M(r,d)$ is the fraction of
        $\partial B_r(p_d)$ lying in the shell $\{0<\Phi\leq d\}$.
        Substituting $\sigma_7(v)=\frac{3}{4}(1-v^2)$ into~\eqref{eq::claim_shell_density} of Lemma~\ref{lemma::shell_density} gives
        \begin{equation}\label{eq::shell_integral}
            \frac{2r^6M}{d}=\frac{3}{2d}\int_{r-1}^{r+1}\nu^6
            \int_0^1\chi_{\{v\nu^4\leq d\}}(1-v^2)
            p_{d,v}(\tau(\nu))\,\d v\,\d \nu.
        \end{equation}
        Since $r-1<\rho<r+1$ and $\tau(\nu)$ changes sign at $\nu=\rho$,
        we split the interval of integration in~\eqref{eq::shell_integral} into
        \begin{equation*}
            I_-\coloneq(r-1,\rho)\quad\text{and}\quad I_+\coloneq(\rho,r+1).
        \end{equation*}
        Let also
        \begin{equation*}
            M_\pm\coloneq\frac{3}{4r^6}\int_{I_\pm}\nu^6
            \int_0^1\chi_{\{v\nu^4\leq d\}}(1-v^2)
            p_{d,v}(\tau(\nu))\,\d v\,\d \nu,
        \end{equation*}
        so that $M=M_-+M_+$.
        \smallskip
        
        We first estimate $M_-$. Notice that, for every $\nu>0$, we have
        \begin{equation*}
            \int_0^1\chi_{\{v\nu^4\leq d\}}\,\d v
            =\big|\{v\in(0,1):v\nu^4\leq d\}\big|
            =\min\left\{1,\frac{d}{\nu^4}\right\}
            \leq\frac{d}{\nu^4}.
        \end{equation*}
        Since $1-v^2\leq1$ and $p_{d,v}\leq\frac4\pi$, we obtain
        \begin{equation} \label{eq::estimate_M_-}
            \begin{split}
                &\frac{2r^6M_-}{d} \leq\frac{6}{\pi d}\int_{r-1}^{\rho}\nu^6 \int_0^1\chi_{\{v\nu^4\leq d\}}\,\d v\,\d \nu\\
                &\qquad\leq\frac{6}{\pi d}\int_{r-1}^{\rho}\nu^6\frac{d}{\nu^4}\,\d \nu =\frac{2}{\pi}\big(\rho^3-(r-1)^3\big) \leq\frac{2}{\pi}\rho^3.
            \end{split}
        \end{equation}
		\smallskip

        To estimate $M_+$, we make the change of variable $t\coloneq\tau(\nu)$
        on $I_+=(\rho,r+1)$.
        Since $\tau(\rho)=0$ and $\tau(r+1)=1$, we have $t\in(0,1)$. Moreover,
        \begin{equation*}
            \nu=t+\sqrt{\rho^2+t^2},\qquad
            p\coloneq\frac{t}{\sqrt{\rho^2+t^2}}\in(0,1),\quad\text{and}\quad
            \frac{\d \nu}{\d t}=1+p.
        \end{equation*}
        Thus, by Fubini's Theorem,
        \begin{equation}\label{eq::positive_shell_t}
            \frac{2r^6M_+}{d}
            =\frac{3}{2d}\int_0^1(1-v^2)\int_0^1
            \chi_{\{v\nu^4\leq d\}}\nu^6(1+p)\,p_{d,v}(t)\,\d t\,\d v.
        \end{equation}

        To evaluate the inner integral in~\eqref{eq::positive_shell_t}, we pick $v\in(0,1)$. By~\eqref{eq::coordinate_weight} and the definition of $p_{d,v}$ in~\eqref{eq::convolution_density}, we have that, for every bounded measurable function $F$,
        \begin{equation} \label{eq::angular_representation}
            \int_{-1}^1 F(t)p_{d,v}(t)\,\d t =\iint_{\S^3\times\S^3}F\big(e_1\cdot(\alpha\xi+\beta\eta)\big) \,\d \omega_3(\xi)\,\d \omega_3(\eta).
        \end{equation}
        For $\xi,\eta\in\S^3$, set $u\coloneq\xi\cdot\eta$, and
        \begin{equation*}
            Q\coloneq|\alpha\xi+\beta\eta|^2 =\alpha^2+\beta^2+2\alpha\beta u =\frac{1+d\, v+\lambda\sqrt{1-v^2}\,u}{2}.
        \end{equation*}
        Since $\alpha^2-\beta^2=\frac{d+v}{2}>0$, the triangle inequality and the Cauchy--Schwarz inequality give
        \begin{equation*}
            0<\alpha-\beta\leq\sqrt Q\leq\alpha+\beta =\frac{\sqrt{(1+d)(1+v)}+\sqrt{(1-d)(1-v)}}{2} \leq\frac{\sqrt{2}\sqrt{2}}{2}=1.
        \end{equation*}

        We observe that, by the invariance of $\omega_3\otimes\omega_3$ under simultaneous rotations of $\xi$ and $\eta$,~\eqref{eq::angular_representation} remains unchanged if we replace $e_1$ by any $e\in\S^3$. Thus, averaging in $e$ and applying~\eqref{eq::coordinate_weight}
        first in $e$ and then in $\eta$, we find
        \begin{equation*}
            \begin{split}
                &\int_{-1}^1 F(t)p_{d,v}(t)\,\d t =\iint_{\S^3\times\S^3}\int_{\S^3} F\big(e\cdot(\alpha\xi+\beta\eta)\big) \,\d \omega_3(e)\,\d \omega_3(\eta)\,\d \omega_3(\xi)\\
                &\qquad=\iint_{\S^3\times\S^3}\int_{-1}^1 F(a\sqrt Q)\sigma_3(a)\,\d a\,\d \omega_3(\eta)\,\d \omega_3(\xi)\\
                &\qquad=\int_{-1}^1\sigma_3(u)\int_{-1}^1 F(a\sqrt Q)\sigma_3(a)\,\d a\,\d u,
            \end{split}
        \end{equation*}
        where $a\coloneq e\cdot\frac{\alpha\xi+\beta\eta}{\sqrt Q}$.
        Applying this identity to~\eqref{eq::positive_shell_t} with
        \begin{equation*}
            F(t)\coloneq\chi_{\{0<t<1,\ v\nu^4\leq d\}}\nu^6(1+p),
        \end{equation*}
        and restricting the integration to $a>0$, we obtain
        \begin{equation*}
            \frac{2r^6M_+}{d}=\frac{3}{2d}\int_0^1\sigma_3(a)
            \int_0^1(1-v^2)\int_{-1}^1
            \chi_{\{v\nu^4\leq d\}}\nu^6(1+p)\sigma_3(u)\,\d u\,\d v\,\d a.
        \end{equation*}

        Since $t=a\sqrt Q$, we have
        \begin{equation*}
            \begin{split}
                \nu &= a\sqrt Q+\sqrt{\rho^2+a^2Q}\\
                &=a\sqrt{\frac{1+d\, v+\lambda\sqrt{1-v^2}\,u}{2}}
                +\sqrt{\rho^2+a^2\frac{1+d\, v+\lambda\sqrt{1-v^2}\,u}{2}}.
            \end{split}
        \end{equation*}
        Thus, for a given $a$, $\nu$ depends on $u$ and $v$ only through
        $d\, v+\lambda\sqrt{1-v^2}\,u$. We therefore replace $u$ by
        \begin{equation*}
            z\coloneq d\, v+\lambda\sqrt{1-v^2}\,u=2Q-1.
        \end{equation*}
        In the new coordinates,
        \begin{equation*}
            \begin{split}
            	&\nu=a\sqrt{\frac{1+z}{2}}+\sqrt{\rho^2+a^2\frac{1+z}{2}},\\
            	&t=a\sqrt{\frac{1+z}{2}},\\
            	\text{and}\quad &p=\frac{t}{\nu-t}.
            \end{split}
        \end{equation*}
        Moreover, for a given $v\in(0,1)$, we have
        \begin{equation*}
            u=\frac{z-d\, v}{\lambda\sqrt{1-v^2}}\quad\text{and}\quad \d u=\frac{\d z}{\lambda\sqrt{1-v^2}},
        \end{equation*}
        and
        \begin{equation}
        	|u|<1\quad \text{if and only if}\quad |z-d\, v|<\lambda\sqrt{1-v^2}.
        \end{equation}
        Consequently,
        \begin{equation*}
            \begin{split}
                &(1-v^2)\sigma_3(u)\,\d u =\frac{2\sqrt{1-v^2}}{\pi\lambda} \sqrt{1-\frac{(z-d\, v)^2}{\lambda^2(1-v^2)}}\,\d z\\
                &\qquad=\frac{2}{\pi\lambda^2}\sqrt{\lambda^2(1-v^2)-(z-d\, v)^2}\,\d z.
            \end{split}
        \end{equation*}
        Defining
        \begin{equation*}
            \mathcal D\coloneq\big\{(z,v):0<v<1,\ |z-d\, v|<\lambda\sqrt{1-v^2}\big\},
        \end{equation*}
        we conclude that
        \begin{equation*}
            \frac{2r^6M_+}{d}
            =\frac{3}{2d}\int_0^1\sigma_3(a)\iint_{\mathcal D}
            \chi_{\{v\nu^4\leq d\}}\,\nu^6(1+p)
            \frac{2\sqrt{\lambda^2(1-v^2)-(z-d\, v)^2}}{\pi\lambda^2}\,\d z\,\d v\,\d a.
        \end{equation*}
        \smallskip

        For each $a\in(0,1)$, we adopt the change of variables
        \begin{equation}
            \mathcal T\colon(z,v)\longmapsto(s,w)
            \coloneq\left(z-d\,v,v\nu^4\right).
        \end{equation}
        In particular, we have
        \begin{equation}
            \begin{split}
                &v\nu^4\leq d
                \quad\text{if and only if}\quad w\leq d\\
                \text{and}\quad
                &\lambda^2(1-v^2)-(z-d\,v)^2
                =\lambda^2(1-v^2)-s^2
                \leq\lambda^2-s^2.
            \end{split}
        \end{equation}
        By the Cauchy--Schwarz inequality,
        \begin{equation*}
            d\, v+\lambda\sqrt{1-v^2}\leq
            \sqrt{d^2+\lambda^2}\sqrt{v^2+1-v^2}=1.
        \end{equation*}
        Hence, on $\mathcal D$,
        \begin{equation*}
            2Q=1+s+d\,v\geq1+d\,v-\lambda\sqrt{1-v^2}\geq2d\,v>0.
        \end{equation*}
        Moreover, since $Q=\frac{1+z}{2}$ and $t=a\sqrt Q$, we have
        \begin{equation*}
            \partial_z\nu=(1+p)\frac{a}{4\sqrt Q} =\frac{\nu p}{4Q} \quad\text{and}\quad \partial_v\nu=0.
        \end{equation*}
        Therefore,
        \begin{equation*}
            \begin{split}
                \det J\mathcal T(z,v)
                &=\det\begin{pmatrix}
                    1 & -d\\
                    \partial_z w & \partial_v w
                \end{pmatrix}
                =\partial_v w+d\,\partial_z w\\
                &=\nu^4+4d\,v\nu^3\frac{\nu p}{4Q}
                =\frac{\nu^4}{Q}(Q+d\,v p)>0.
            \end{split}
        \end{equation*}
        Moreover, for each $s$ with $|s|<\lambda$,
        \begin{equation*}
            \begin{split}
                &(s+d\,v,v)\in\mathcal D \quad\text{if and only if}\quad 0<v<\sqrt{1-\frac{s^2}{\lambda^2}}\\
            	\text{and}\quad& \frac{\d}{\d v}w(s+d\,v,v)=\det J\mathcal T(s+d\,v,v)>0.
            \end{split}
        \end{equation*}
        Thus $\mathcal T$ is injective on $\mathcal D$.

        Set $\mathcal D_a\coloneq\mathcal T\big(\{(z,v)\in\mathcal D:v\nu^4\leq d\}\big)$.
        Since $\nu^6(1+p)\,\d z\,\d v
        =\frac{Q\nu^2(1+p)}{Q+d\,v p}\,\d s\,\d w$, we have
        \begin{equation*}
            \frac{2r^6M_+}{d}=\frac{3}{2d}\int_0^1 \sigma_3(a)\iint_{\mathcal D_a}
            \frac{Q\nu^2(1+p)}{Q+d\,v p}
            \frac{2\sqrt{\lambda^2(1-v^2)-s^2}}{\pi\lambda^2}\,\d s\,\d w\,\d a.
        \end{equation*}
        We can now bound the radial factor independently of $w$.
        More precisely,
        \begin{equation}\label{eq::jacobian_bound}
            \frac{Q\nu^2(1+p)}{Q+d\,v p}\leq 2(\rho^2+2a^2(1+s)).
        \end{equation}
        
        Multiplying~\eqref{eq::jacobian_bound} by $\frac{Q(Q+d\,v p)}{(\nu-t)^2}$
        reduces it to
        \begin{equation*}
            \begin{split}
                &2\big[Q(1+3p^2)-2d\,v p^2\big](Q+d\,v p)-Q^2(1+p)^3\\
                &\qquad=Q^2(1-p)^3+2d\,v Qp(1-p)^2+4d\,v(Q-d\,v)p^3\geq0,
            \end{split}
        \end{equation*}
        since $0<p<1$ and $0<d\,v\leq Q$.

        Consequently, since $\mathcal D_a\subset(-\lambda,\lambda)\times(0,d]$ and
        $\sqrt{\lambda^2(1-v^2)-s^2}\leq\sqrt{\lambda^2-s^2}$,
        we can apply~\eqref{eq::jacobian_bound} and enlarge the domain of integration to this rectangle.
        Integrating with respect to $w$, we obtain
        \begin{equation*}
            \frac{2r^6M_+}{d}\leq\frac{3}{2}\int_{-\lambda}^\lambda
            \frac{2\sqrt{\lambda^2-s^2}}{\pi\lambda^2}
            \int_0^1 2\sigma_3(a)(\rho^2+2a^2(1+s))\,\d a\,\d s.
        \end{equation*}
        By the evenness of $\sigma_3$ and~\eqref{eq::moments}, we have that
        \begin{equation*}
            \int_0^1 2\sigma_3(a)(\rho^2+2a^2(1+s))\,\d a=\rho^2m_0+2(1+s)m_1=\rho^2+\frac{1+s}{2}.
        \end{equation*}
        Substitution of $s=\lambda u$ and symmetry give
        \begin{equation} \label{eq::estimate_M_+}
            \frac{2r^6M_+}{d}\leq\frac{3}{2}\int_{-1}^1 \sigma_3(u)\left(\rho^2+\frac{1+\lambda u}{2}\right)\,\d u =\frac{3}{2}\left(\rho^2+\frac{1}{2}\right).
        \end{equation}
        
        Combining~\eqref{eq::estimate_M_-} and~\eqref{eq::estimate_M_+} with~\eqref{eq::cone_explicit} of Lemma~\ref{lemma::cone_explicit}, we obtain
        \begin{equation} \label{eq::large_radii_part1}
            \begin{split}
                \frac{r^6 S(r,d)}{d}
                &=\frac{r^6 S_C(r,d)}{d}-\frac{2r^6M_+}{d}-\frac{2r^6M_-}{d}\\
                &\geq\frac98\rho^4+\frac{15}{8}\rho^2+\frac34+\frac{9-5d^2}{128}
                -\frac32\left(\rho^2+\frac12\right)-\frac2\pi\rho^3\\
                &=\frac{9-5d^2}{128}+\frac38\rho^2-\frac2\pi\rho^3+\frac98\rho^4.
            \end{split}
        \end{equation}

        Moreover, using that $r^2=1+\rho^2$, $d\leq1$ and $\pi>3$, we find
        \begin{equation} \label{eq::large_radii_part2}
            \begin{split}
                &\frac{9-5d^2}{128}+\frac38\rho^2-\frac2\pi\rho^3+\frac98\rho^4 -\frac{r^4}{32} =\frac{5(1-d^2)}{128} +\rho^2\left(\frac5{16}-\frac2\pi\rho+\frac{35}{32}\rho^2\right)\\
                &\qquad\geq\rho^2\left(\frac19-\frac23\rho+\rho^2\right)
                =\rho^2\left(\rho-\frac13\right)^2\geq0.
            \end{split}
        \end{equation}
        Multiplying~\eqref{eq::large_radii_part2} by $\frac{d}{r^6}$ yields~\eqref{eq::large_radii} for all $r>1$ and $d\in(0,1)$.
        
        By the continuity of $S$ (see Lemma~\ref{lemma::spherical_levels}), we extend~\eqref{eq::large_radii} to $r=1$ and $d=1$.
    \end{proof}

    Combining Lemma~\ref{lemma::small_radii} and Proposition~\ref{prop::large_radii}, we obtain Theorem~\ref{th::spherical_imbalance}.

    \section{On the sharpness of the estimates}\label{sec::sharpness}

    \subsection{Sharpness at unit radius}\label{sec::unit_sharpness}

    Setting $r=1$ in~\eqref{eq::large_radii}, we obtain
    \begin{equation}
    	S(1,d)\geq d\,\frac{9-5d^2}{128}.
    \end{equation}
    This estimate is asymptotically sharp as $d\searrow0$. More precisely,
    \begin{equation}
    	\lim_{d\searrow0}\frac{S(1,d)}{d}=\frac9{128}.
    \end{equation}
    
    To this end, we first compute the contribution of the shell. Taking $r=1$ in~\eqref{eq::claim_shell_density} of Lemma~\ref{lemma::shell_density} and recalling that $\sigma_7(v)=\frac34(1-v^2)$ for $v\in[0,1]$, we obtain, for every $d\in(0,1)$,
    \begin{equation*}
        \frac{2M(1,d)}{d}=\frac{3}{2d}\int_0^2\nu^6
        \int_0^{\min\{1,\frac{d}{\nu^4}\}}(1-v^2)p_{d,v}\left(\frac{\nu}{2}\right)\,\d v\,\d \nu.
    \end{equation*}

    Now, let us pick $t\in[-1,1]$. Since
    \begin{equation*}
        \lim_{(d,v)\to(0,0)} \alpha=\lim_{(d,v)\to(0,0)} \beta= \frac12,
    \end{equation*}
    taking the limit in~\eqref{eq::convolution_density}, we obtain 
    \begin{equation*}
        \lim_{(d,v)\to(0,0)} \frac1\alpha\sigma_3\left(\frac{t-\beta m}{\alpha}\right)\sigma_3(m)
        = 2\sigma_3(2t-m)\sigma_3(m)\leq \frac4\pi\sigma_3(m),
    \end{equation*}
    for every $m\in[-1,1]$.
    
    Hence, thanks to the Dominated Convergence Theorem, we find
    \begin{equation}\label{eq::limiting_density}
        \lim_{(d,v)\to(0,0)}p_{d,v}(t)
        =2\int_{-1}^1\sigma_3(2t-m)\sigma_3(m)\,\d m
        \eqcolon p_{0,0}(t).
    \end{equation}

    Let $\nu\in(0,2)$ and $d\in(0,\min\{1,\nu^4\})$.
    By~\eqref{eq::density_continuity} and the Mean Value Theorem,
    there exists $v_d\in(0,\frac{d}{\nu^4})$ such that
    \begin{equation*}
        \frac{\nu^4}{d}\int_0^{\frac{d}{\nu^4}}(1-v^2)p_{d,v}\left(\frac{\nu}{2}\right)\,\d v
        =(1-v_d^2)p_{d,v_d}\left(\frac{\nu}{2}\right).
    \end{equation*}
    Since $0<v_d<\frac{d}{\nu^4}\to0$ as $d\searrow0$,~\eqref{eq::limiting_density} yields
    \begin{equation*}
        \lim_{d\searrow0}\frac{\nu^6}{d}
        \int_0^{\frac{d}{\nu^4}}(1-v^2)p_{d,v}\left(\frac{\nu}{2}\right)\,\d v
        =\nu^2p_{0,0}\left(\frac{\nu}{2}\right).
    \end{equation*}
    For every $d\in(0,1)$ and $\nu\in(0,2)$, we also have
    \begin{equation*}
        0\leq\frac{3\nu^6}{2d}\int_0^{\min\{1,\frac{d}{\nu^4}\}}(1-v^2)
        p_{d,v}\left(\frac{\nu}{2}\right)\,\d v
        \leq\frac{6\nu^6}{\pi d}\min\left\{1,\frac{d}{\nu^4}\right\}
        \leq\frac{6\nu^2}{\pi}.
    \end{equation*}
    
    Using again the Dominated Convergence Theorem, in combination with the change of variable $t\coloneq\frac{\nu}{2}$, we obtain
    \begin{equation*}
        \lim_{d\searrow0}\frac{2M(1,d)}{d}
        =\frac32\int_0^2\nu^2p_{0,0}\left(\frac{\nu}{2}\right)\,\d \nu
        =12\int_0^1 t^2p_{0,0}(t)\,\d t.
    \end{equation*}
    By~\eqref{eq::limiting_density}, the evenness of $\sigma_3$ and~\eqref{eq::moments}, we infer that
    \begin{equation*}
        \begin{split}
            &2\int_0^1 t^2p_{0,0}(t)\,\d t =\int_{-1}^1 t^2p_{0,0}(t)\,\d t =\frac14\int_{-1}^1\int_{-1}^1 (u^2+2um+m^2)\sigma_3(u)\sigma_3(m)\,\d u\,\d m\\
            &\qquad\qquad=\frac14(m_1m_0+m_0m_1)=\frac18.
        \end{split}
    \end{equation*}
    Thus, we find
    \begin{equation} \label{eq::lim_M}
    	\lim_{d\searrow0}\frac{2M(1,d)}{d}=\frac34.
    \end{equation}
    
    Furthermore, by letting $r\searrow1$ in~\eqref{eq::cone_explicit}, we obtain
    \begin{equation} \label{eq::lim_S_C}
        \frac{S_C(1,d)}{d}=\frac34+\frac{9-5d^2}{128}\longrightarrow\frac34+\frac{9}{128},
    \end{equation}
    as $d\searrow0$. Combining~\eqref{eq::lim_M} and~\eqref{eq::lim_S_C}, we conclude that
    \begin{equation}
        \lim_{d\searrow0}\frac{S(1,d)}{d}
        =\lim_{d\searrow0}\left(\frac{S_C(1,d)}{d}-\frac{2M(1,d)}{d}\right)
        =\frac34+\frac9{128}-\frac34=\frac9{128},
    \end{equation}
	as desired.
	
    % The two-term expansion and the quantitative estimates in Sections 2 and 4
    % were suggested in the fourth review (referee-report-round4.tex, pp. 7--8).
    \subsection{Sharpness of the orders at small radii and small levels}\label{sec::small_orders}

    The two asymptotic formulas in~\eqref{eq::small_regimes} follow by dividing the expansion in Proposition~\ref{prop::small_orders} by $d^3\, r$ when $r=o(d)$ and by $d\, r^3$ when $d=o(r)$.

    \begin{prop}\label{prop::small_orders}
        As $(r,d)\to(0,0)$ with $r,d>0$, we have
        \begin{equation*}
            S(r,d)=\frac{384}{35\pi}d^3\, r+\frac{16}{105\pi}d\, r^3
            +O\big(d\, r(d^2+r^2)^2\big).
        \end{equation*}
    \end{prop}
    \begin{proof}
        For $|d|<1$, let $\alpha_\pm\coloneq\sqrt{\frac{1\pm d}{2}}$ and
        $p_d\coloneq(\alpha_+e_1,\alpha_-e_1)$. Let us also define 
        \begin{equation}
            \nu_d\coloneq\frac{\nabla\Phi(p_d)}{|\nabla\Phi(p_d)|}  =\frac{(\alpha_+^3e_1,-\alpha_-^3e_1)}{\sqrt{\alpha_+^6+\alpha_-^6}}.
        \end{equation}
        Since $|\nabla\Phi(p_d)|=2\sqrt{1+3d^2}\geq2$, $\nu_d$ is well-defined.
        
        Let us consider coordinates $(X_1,X',Y_1,Y')$ in $\R^8$, with $X',Y'\in\R^3$, and define
        \begin{equation*}
            R_d\coloneq
            \begin{pmatrix}
                \frac{\alpha_+^3}{\sqrt{\alpha_+^6+\alpha_-^6}} & 0 &
                \frac{\alpha_-^3}{\sqrt{\alpha_+^6+\alpha_-^6}} & 0\\[6pt]
                0 & I_3 & 0 & 0\\[4pt]
                -\frac{\alpha_-^3}{\sqrt{\alpha_+^6+\alpha_-^6}} & 0 &
                \frac{\alpha_+^3}{\sqrt{\alpha_+^6+\alpha_-^6}} & 0\\[6pt]
                0 & 0 & 0 & I_3
            \end{pmatrix}\in\mathrm{SO}(8).
        \end{equation*}
        We observe that $R_d$ depends smoothly on $d$, and
        \begin{equation*}
            R_d(e_1,0)=\nu_d\quad\text{and}\quad
            R_d\big(\S^7\cap(e_1,0)^\perp\big)=\S^7\cap\nu_d^\perp.
        \end{equation*}
        Identifying $\S^6$ with $\S^7\cap(e_1,0)^\perp$, we write
        \begin{equation*}
            \theta=\theta_d(t,\xi)\coloneq t\nu_d+\sqrt{1-t^2}\,R_d\xi,
        \end{equation*}
		with $t\in[-1,1]$ and $\xi\in\S^6$.
		
        For small $r,d$, we also define
        \begin{equation*}
            \mathcal F(r,d,t,\xi)\coloneq
            \int_0^1\nabla\Phi(p_d+ur\theta)\cdot\theta\,\d u=
            \begin{cases}
                \displaystyle\frac{\Phi(p_d+r\theta)-d}{r} &\text{if }r\neq0,\\
                \\
                |\nabla\Phi(p_d)|t &\text{if }r=0.
            \end{cases}
        \end{equation*}
        
        Employing a Taylor expansion with respect to $r$ gives
        \begin{equation*}
            \mathcal F(r,d,t,\xi)=|\nabla\Phi(p_d)|t
            +\frac r2 D^2\Phi(p_d)[\theta,\theta]+O(r^2),
        \end{equation*}
        uniformly in $t,\xi$ and $|d|\leq\frac12$.
        
        Moreover, for $|t|\leq\frac12$, we have
        \begin{equation}
           \begin{split}
            & \partial_t\theta_d=\nu_d-\frac{t}{\sqrt{1-t^2}}R_d\xi\\
           	\text{and}\quad &\partial_t\mathcal F=\nabla\Phi(p_d+r\theta)\cdot\partial_t\theta_d =|\nabla\Phi(p_d)|+O(|r|).
           \end{split}
        \end{equation}
        Thus, for $|r|$ sufficiently small, we infer that
        \begin{equation*}
        	\mathcal F(r,d,t,\xi)
            \begin{cases}
                \leq-1+\frac12<0 \quad&\text{if }t\leq-\frac12,\\
                \\
                \geq1-\frac12>0 \quad&\text{if }t\geq\frac12,
            \end{cases}
        \end{equation*}
        and
        \begin{equation}
        	\partial_t\mathcal F(r,d,t,\xi) \geq2-\frac12>0,
        \end{equation}
        for all $t\in[-1/2,1/2]$.
        Hence there exists a unique $t_*=t_*(r,d,\xi)\in(-\frac12,\frac12)$ such that
        \begin{equation}
            \begin{split}
                &\mathcal F(r,d,t_*,\xi)=0\\
            	\text{and}\quad&\sgn\mathcal F(r,d,t,\xi)=\sgn(t-t_*).
            \end{split}
        \end{equation}
        
        Therefore, by the Implicit Function Theorem, $t_*$ is smooth. Besides, since $t_*(0,d,\xi)=0$
        and $\theta_d(0,\xi)=R_d\xi$, we have
        \begin{equation*}
            \partial_r t_*(0,d,\xi)
            =-\frac{\partial_r\mathcal F(0,d,0,\xi)}{\partial_t\mathcal F(0,d,0,\xi)}
            =-\frac{D^2\Phi(p_d)[R_d\xi,R_d\xi]}{2|\nabla\Phi(p_d)|}.
        \end{equation*}

        For $r\neq0$, we extend $S$ to negative $r$ and $d$ by setting
        \begin{equation*}
            S(r,d)\coloneq\int_{\S^7}\sgn\left(\frac{\Phi(p_d+r\theta)-d}{r}\right)
            \,\d \omega_7(\theta).
        \end{equation*}
        
        Applying~\eqref{eq::sphere_slicing} in Lemma~\ref{lemma::sphere_slicing}
        with $n=7$ and $e=\nu_d$, and using the change of variables
        $\xi\mapsto R_d\xi$ on the equator, we obtain 
        \begin{equation} \label{eq::S_alternative}
            \begin{split}
                &S(r,d)=\frac{16}{5\pi}\int_{\S^6}\int_{-1}^1
                \sgn(t-t_*)(1-t^2)^{\frac52}\,\d t\,\d \omega_6(\xi)\\
                &\qquad=-\frac{32}{5\pi}\int_{\S^6}\int_0^{t_*(r,d,\xi)}
                (1-t^2)^{\frac52}\,\d t\,\d \omega_6(\xi),
            \end{split}
        \end{equation}
        where we have also used that $\frac{|\S^6|}{|\S^7|}=\frac{16}{5\pi}$.
        Since $t_*$ is smooth and $|t_*|<\frac12$, we extend $S(0,d)=0$ at $r=0$ by means of~\eqref{eq::S_alternative}.

        Recall that $T(X,Y)\coloneq(Y,X)$, so that $Tp_d=p_{-d}$ and $\Phi(Ty)=-\Phi(y)$ (see~\eqref{eq::Phi_antisymm}). Using this, in combination with the change of variables $\theta\mapsto-\theta$ (for $r\neq0$),
        we obtain
        \begin{equation} \label{eq::S_odd}
            \begin{split}
            	&S(-r,d)=\int_{\S^7}\sgn\left(\frac{\Phi(p_d+r\theta)-d}{-r}\right) \,\d \omega_7(\theta)\\
            	&\qquad=-S(r,d) = \int_{\S^7}\sgn\left(\frac{\Phi(T(p_d+r\theta))+d}{r}\right) \,\d \omega_7(\theta)\\
            	&\qquad=S(r,-d).
            \end{split}
        \end{equation}
        %Both identities hold at $r=0$ by continuity.

        Moreover, differentiating~\eqref{eq::S_alternative} with respect to $r$ and using
        $t_*(0,d,\xi)=0$, we obtain
        \begin{equation*}
            \begin{split}
                \partial_r S(0,d)
                &=-\frac{32}{5\pi}\int_{\S^6}
                \left[(1-t_*^2)^{\frac52}\partial_r t_*\right]_{r=0}\,\d \omega_6(\xi)\\
                &=\frac{16}{5\pi|\nabla\Phi(p_d)|}
                \int_{\S^6}D^2\Phi(p_d)[R_d\xi,R_d\xi]\,\d \omega_6(\xi).
            \end{split}
        \end{equation*}
        Let $(\mathbf e_1,\ldots,\mathbf e_8)$ be the standard basis of $\R^8$. Since $\xi\in\S^7\cap \mathbf e_1^\perp$, we have
        \begin{equation*}
            R_d\xi=\sum_{i=2}^8\xi_i R_d \mathbf e_i,\quad\text{with } \sum_{i=2}^8\xi_i^2=1.
        \end{equation*}
        For $2\leq i,j\leq8$, invariance of $\omega_6$ under the change of sign
        of $\xi_i$ and under permutations of the coordinates gives
        \begin{equation}
            \begin{aligned}
                &\int_{\S^6}\xi_i^2\,\d \omega_6(\xi)=\frac17\int_{\S^6}\sum_{j=2}^8\xi_j^2\,\d \omega_6(\xi)=\frac17\\
                \text{and}\quad&\int_{\S^6}\xi_i\xi_j\,\d \omega_6(\xi)=-\int_{\S^6}\xi_i\xi_j\,\d \omega_6(\xi)=0 \qquad\text{if }i\neq j.
            \end{aligned}
        \end{equation}
        Since $(R_d \mathbf e_1,\ldots,R_d \mathbf e_8)$ is an orthonormal basis of $\R^8$
        and $R_d \mathbf e_1=\nu_d$, we find
        \begin{equation*}
            \begin{split}
                &\int_{\S^6}D^2\Phi(p_d)[R_d\xi,R_d\xi]\,\d \omega_6(\xi) =\sum_{i,j=2}^8 D^2\Phi(p_d)[R_d \mathbf e_i,R_d \mathbf e_j]
                \int_{\S^6}\xi_i\xi_j\,\d \omega_6(\xi)\\
                &\qquad=\frac17\sum_{i=2}^8 D^2\Phi(p_d)[R_d \mathbf e_i,R_d \mathbf e_i]
                =\frac17\big(\Delta\Phi(p_d)-D^2\Phi(p_d)[\nu_d,\nu_d]\big).
            \end{split}
        \end{equation*}
        Consequently,
        \begin{equation*}
            \partial_r S(0,d)=\frac{16}{35\pi|\nabla\Phi(p_d)|}
            \big(\Delta\Phi(p_d)-D^2\Phi(p_d)[\nu_d,\nu_d]\big).
        \end{equation*}

        Now, differentiating $\Phi(X,Y)=|X|^4-|Y|^4$ gives
        \begin{equation}
            \begin{split}
                &\nabla\Phi(X,Y)=4\big(|X|^2X,-|Y|^2Y\big)\\
                \text{and}\quad& D^2\Phi(X,Y)=
                4\begin{pmatrix}
                    |X|^2I_4+2X\otimes X&0\\
                    0&-|Y|^2I_4-2Y\otimes Y
                \end{pmatrix}.
            \end{split}
        \end{equation}
        Recalling that $p_d=(\alpha_+e_1,\alpha_-e_1)$ and $\alpha_\pm^2=\frac{1\pm d}{2}$, we find
        \begin{equation*}
            \begin{split}
                &|\nabla\Phi(p_d)|=4\sqrt{\alpha_+^6+\alpha_-^6}=2\sqrt{1+3d^2},\\
                &\Delta\Phi(p_d)=24(\alpha_+^2-\alpha_-^2)=24d,\\
                \text{and}\quad& D^2\Phi(p_d)[\nu_d,\nu_d]=12\frac{\alpha_+^8-\alpha_-^8}{\alpha_+^6+\alpha_-^6} =\frac{24d\, (1+d^2)}{1+3d^2}.
            \end{split}
        \end{equation*}
        Consequently,
        \begin{equation} \label{eq::partial_r_S_0_d}
            \partial_r S(0,d)=\frac{384d^3}{35\pi(1+3d^2)^{\frac{3}{2}}}.
        \end{equation}
		
		% marker 1
        To compute the coefficient of $d\,r^3$, we recall the notation introduced in Sections~\ref{sec::disk} and~\ref{sec::truncation}, and we differentiate~\eqref{eq::sphere_semicircles}
        with respect to $d$ at $d=0$. We observe that $S$ depends on $d$ only through $g(\kappa A_h(x))$, and
        \begin{equation*}
            \partial_d g(\kappa A_h(x))
            =\frac{4}{\pi}\sqrt{\big(1-\kappa^2 A_h(x)^2\big)_+}\,
            \frac{A_h(x)}{(1-d^2)^{\frac32}}.
        \end{equation*}
        For $h=r\ell$, substituting $w=1+hx$ and $z=h\sqrt{1-x^2}$ gives
        \begin{equation*}
            \begin{split}
                &\frac{p(x)\omega_{r,\ell}(x)A_h(x)}{\sqrt{1-x^2}} =\frac{(w^2-z^2)(w^2+z^2)-1}{2h(w^2+z^2)} \sqrt{w-\frac{r^2(1-\ell^2)}4}\\
                &\qquad\qquad=\frac{4x+6hx^2+4h^2x^3+h^3(2x^2-1)}{2(1+2hx+h^2)} \sqrt{1+hx-\frac{r^2(1-\ell^2)}4}.
            \end{split}
        \end{equation*}
        Notice that the last expression is smooth on $[0,\frac12]\times[0,1]\times[-1,1]$ in $(r,\ell,x)$, since
        \begin{equation*}
            1+2hx+h^2\geq(1-h)^2\geq\frac14\quad\text{and}\quad
            1+hx-\frac{r^2(1-\ell^2)}4\geq 1-r-\frac{r^2}4\geq\frac7{16}.
        \end{equation*}
        Thus, for $d\in[0,\frac12]$,
        \begin{equation*}
            \left|p(x)\omega_{r,\ell}(x)\,\partial_d g(\kappa A_h(x))\right|
            \leq C p(x)\omega_{r,\ell}(x)|A_h(x)|
            \leq C\sqrt{1-x^2}.
        \end{equation*}
        % marker 2
        Differentiating under the integral sign by the Dominated Convergence Theorem, we obtain
        \begin{equation}\label{eq::small_level_derivative}
            \begin{split}
            	&\partial_d S(r,0)=\lim_{d\searrow0}\frac{S(r,d)}{d} =\frac{96}{\pi^2}\int_0^1\ell^4\sqrt{1-\ell^2} \int_{-1}^1p(x)\omega_{r,\ell}(x)A_h(x)\,\d x\,\d \ell\\
            	&\qquad=\frac{96}{\pi^2}\int_0^1\ell^4\sqrt{1-\ell^2} \int_{-1}^1 \sqrt{1-x^2}\, \frac{p(x)\omega_{r,\ell}(x)A_h(x)}{\sqrt{1-x^2}}\,\d x\,\d \ell.
            \end{split}
        \end{equation}

        Taylor's formula at $r=0$ gives, uniformly in $x$ and $\ell$,
        \begin{equation} \label{eq::angular_integrand}
            \begin{split}
                \frac{p(x)\omega_{r,\ell}(x)A_h(x)}{\sqrt{1-x^2}}
                &=2x+h\left(-x^2+\frac{x}{2}\,2x\right) +h^2\left(\frac{13}{4}x^3-2x\right)-\frac{r^2(1-\ell^2)x}{4}\\
                &\quad+h^3\left(-\frac{23}{4}x^4+5x^2-\frac12\right) +\frac{hr^2(1-\ell^2)x^2}{4}+O(r^4)\\
                &= 2x+\frac{r^2x}{4}\left(13\ell^2x^2-1-7\ell^2\right) \\
                &\quad+\frac{r^3\ell}{4} \left(-23\ell^2x^4+(1+19\ell^2)x^2-2\ell^2\right) +O(r^4).
            \end{split}
        \end{equation}
        
        Recalling that $\sqrt{1-x^2}=\frac{\pi}{2}\sigma_3(x)$, we integrate~\eqref{eq::angular_integrand} against this weight. Since the odd terms in $x$ give no contribution, by~\eqref{eq::moments} we obtain
        \begin{equation} \label{eq::angular_integrand_2}
            \begin{split}
                &\int_{-1}^1 \sqrt{1-x^2}\, \frac{p(x)\omega_{r,\ell}(x)A_h(x)}{\sqrt{1-x^2}}\,\d x =h^3\left(-\frac{23\pi}{64}+\frac{5\pi}{8}-\frac{\pi}{4}\right)+\frac{\pi hr^2(1-\ell^2)}{32}+O(r^4)\\
                &\qquad=\frac{\pi r^3}{64}\ell(2-\ell^2)+O(r^4).
            \end{split}
        \end{equation}
        Substituting~\eqref{eq::angular_integrand_2} into~\eqref{eq::small_level_derivative} and using the uniformity
        of the remainder in $\ell$, we obtain
        \begin{equation} \label{eq::partial_d_S_r_0}
            \begin{split}
                &\lim_{r\searrow0}\frac{\partial_d S(r,0)}{r^3} =\frac{3}{2\pi}\int_0^1\ell^5\sqrt{1-\ell^2}\big(1+(1-\ell^2)\big)\,\d \ell\\
                &\qquad=\frac{3}{2\pi}\left(\frac{8}{105}+\frac{8}{315}\right)=\frac{16}{105\pi}.
            \end{split}
        \end{equation}
        
        Furthermore, it follows from \eqref{eq::partial_r_S_0_d} that $\partial_r S(0,d)=O(d^3)$, and hence $\partial_r\partial_d S(0,0)=0$.
        Besides, using a Taylor expansion in combination with~\eqref{eq::partial_r_S_0_d} and~\eqref{eq::partial_d_S_r_0}, we obtain
        \begin{equation}
            \begin{split}
            	&\frac{1}{6}\partial_r\partial_d^3 S(0,0) =\lim_{d\searrow0}\frac{\partial_r S(0,d)}{d^3}=\frac{384}{35\pi}\\
            	\text{and}\quad&\frac{1}{6}\partial_r^3\partial_d S(0,0) =\lim_{r\searrow0}\frac{\partial_d S(r,0)}{r^3}=\frac{16}{105\pi}.
            \end{split}
        \end{equation}
        Since $S$ is odd in each variable (see~\eqref{eq::S_odd} above), $\partial_r\partial_d S$ is even in each variable, and a third-order Taylor expansion entails that
        \begin{equation}
            \begin{split}
            	&\partial_r\partial_d S(\rho,\delta) =\frac{1}{2}\partial_r^3\partial_d S(0,0)\rho^2 +\frac{1}{2}\partial_r\partial_d^3 S(0,0)\delta^2 +O\big((\rho^2+\delta^2)^2\big)\\
            	&\qquad = \frac{3\cdot16}{105\pi}\rho^2 + \frac{3\cdot384}{35\pi}\delta^2 +O\big((\rho^2+\delta^2)^2\big),
            \end{split}
        \end{equation}
        for all $\rho\in(0,r)$ and $\delta\in(0,d)$.
        
        Finally, since $S(r,0)=S(0,d)=0$, using $u^2+v^2\leq r^2+d^2$ on $[0,r]\times[0,d]$ together with the Fundamental Theorem of Calculus, we obtain
        \begin{equation}
            S(r,d) =\int_0^r\int_0^d\partial_r\partial_d S(u,v)\,\d v\,\d u =\frac{384}{35\pi}d^3\, r+\frac{16}{105\pi}d\, r^3 +O\big(d\, r(r^2+d^2)^2\big),
        \end{equation}
        as desired.
    \end{proof}

    % ————————————————————————————————————————
    % Polar coordinates and normalized surface measure
    % ————————————————————————————————————————

    \appendix
    \section{Polar coordinates and normalized surface measure}\label{sec::polar_coordinates}

    Here, we collect the integration formulas used in the spherical comparison and in the proofs of Corollaries~\ref{cor::strict_s_min} and~\ref{cor::radial_deficit}. We write $\d S_j$ for surface area on $\S^j$ and $\d \omega_j\coloneq \frac{\d S_j}{|\S^j|}$. All the functions $F$ and $G$ below are assumed to be nonnegative or integrable.

    \subsection*{Integration on the sphere}\label{sec::sphere_coordinates}

    We first recall how to integrate over $\S^n$ by slicing it with hyperplanes orthogonal to a given direction.

    \begin{lemma}\label{lemma::sphere_slicing}
        Let $n\in\N\setminus\{0\}$ and $e\in\S^n$. Identify $\S^{n-1}$ with $\S^n\cap e^\perp$ (with the normalized counting measure when $n=1$). Then
        \begin{equation}\label{eq::sphere_slicing}
            \int_{\S^n}F(\theta)\,\d \omega_n(\theta) =\frac{|\S^{n-1}|}{|\S^n|}\int_{-1}^1(1-t^2)^{\frac{n-2}{2}} \int_{\S^{n-1}}F\left(te+\sqrt{1-t^2}\,\xi\right) \,\d \omega_{n-1}(\xi)\,\d t.
        \end{equation}
        In particular, for every $e\in\S^3$, we have
        \begin{equation}\label{eq::coordinate_weight}
            \int_{\S^3} G(e\cdot\xi)\,\d \omega_3(\xi) =\frac2\pi\int_{-1}^1 G(t)\sqrt{1-t^2}\,\d t.
        \end{equation}
        Moreover, for every integer $j\geq0$, let
        \begin{equation*}
            m_j\coloneq\int_{-1}^1 t^{2j}\sigma_3(t)\,\d t
            =\frac2\pi\int_{-1}^1 t^{2j}\sqrt{1-t^2}\,\d t.
        \end{equation*}
        Then,
        \begin{equation}\label{eq::moments}
            m_0=1,\quad m_1=\frac{1}{4},\quad m_2=\frac{1}{8},\quad\text{and}\quad m_3=\frac{5}{64}.
        \end{equation}
    \end{lemma}

    \begin{proof}
        For $\theta\in\S^n\setminus\{\pm e\}$, let us set
        \begin{equation*}
            t\coloneq e\cdot\theta\quad\text{and}\quad
            \xi\coloneq\frac{\theta-te}{\sqrt{1-t^2}}\in\S^n\cap e^\perp,
        \end{equation*}
        so that
        \begin{equation}\label{eq::param_sphere}
            \theta=te+\sqrt{1-t^2}\,\xi.
        \end{equation}
        Let $(\zeta_i)_{i=1}^{n-1}$ be an orthonormal basis of $T_\xi(\S^n\cap e^\perp)$.
        In this system of coordinates, the tangent vectors are given by
        \begin{equation*}
            \begin{aligned}
                &\upsilon_i\coloneq\sqrt{1-t^2}\,\zeta_i,\quad i=1,\ldots,n-1\\
                \text{and}\quad&\upsilon_n\coloneq e-\frac{t}{\sqrt{1-t^2}}\,\xi.
            \end{aligned}
        \end{equation*}
        Since $\zeta_i\cdot e=\zeta_i\cdot\xi=0$, the vectors $\upsilon_i$ are mutually orthogonal, namely
        \begin{equation}
        	\upsilon_i\cdot\upsilon_j=0,\quad\text{for all }i\neq j.
        \end{equation}
        Hence,
        \begin{equation*}
            \begin{split}
                &\d S_n(\theta) =\left(\prod_{i=1}^n|\upsilon_i|\right)\d S_{n-1}(\xi)\,\d t =(1-t^2)^{\frac{n-1}{2}}\sqrt{1+\frac{t^2}{1-t^2}}\,\d S_{n-1}(\xi)\,\d t\\
                &\qquad=(1-t^2)^{\frac{n-2}{2}}\,\d S_{n-1}(\xi)\,\d t.
            \end{split}
        \end{equation*}
        Dividing by $|\S^n|$ gives~\eqref{eq::sphere_slicing}.

        Now, when $n=3$, taking $F\equiv1$ in~\eqref{eq::sphere_slicing} gives
        \begin{equation} \label{eq::ratio_S_3_S_2}
            \frac{|\S^3|}{|\S^2|}=\int_{-1}^1\sqrt{1-t^2}\,\d t
            =\int_0^\pi\sin^2\alpha\,\d \alpha=\frac{\pi}{2}.
        \end{equation}
        Therefore, taking $F(\theta)=G(e\cdot\theta)$ and using~\eqref{eq::ratio_S_3_S_2}, we infer~\eqref{eq::coordinate_weight}.

        Finally, taking $G\equiv1$ in~\eqref{eq::coordinate_weight}, we obtain $m_0=1$. Also, for every integer $j\geq0$, we have
        \begin{equation*}
            0=\frac{2}{\pi}\int_{-1}^1\frac{\d}{\d t}\left(t^{2j+1}(1-t^2)^{\frac{3}{2}}\right)\,\d t
            =(2j+1)m_j-(2j+4)m_{j+1}.
        \end{equation*}
        Thus, taking successively $j=0,1,2$, we obtain~\eqref{eq::moments}.
    \end{proof}

    \begin{lemma}\label{lemma::sphere_coordinates}
        For $v\in(-1,1)$ and $\xi,\eta\in\S^3$, let
        \begin{equation*}
            \Theta(v,\xi,\eta)\coloneq
            \left(\sqrt{\frac{1+v}{2}}\,\xi,\sqrt{\frac{1-v}{2}}\,\eta\right).
        \end{equation*}
        Then $\Phi(\Theta(v,\xi,\eta))=v$ and
        \begin{equation}\label{eq::sphere_coordinates}
            \int_{\S^7} F(\theta)\,\d \omega_7(\theta)
            =\frac34\int_{-1}^1(1-v^2)
            \int_{\S^3}\int_{\S^3} F(\Theta(v,\xi,\eta))
            \,\d \omega_3(\eta)\,\d \omega_3(\xi)\,\d v.
        \end{equation}
    \end{lemma}

    \begin{proof}
        For $\theta=(X,Y)\in\S^7$ with $X,Y\neq0$, we adopt the system of coordinates 
        $$\theta=(\cos\varphi\,\xi,\sin\varphi\,\eta)$$ 
        with
        \begin{equation} \label{eq::change_var_theta}
            \begin{split}
                &\varphi\coloneq\arccos|X|,\\
                &\xi\coloneq\frac{X}{|X|},\\
                \text{and}\quad&\eta\coloneq\frac{Y}{|Y|}.
            \end{split}
        \end{equation}
        Here $0<\varphi<\frac{\pi}{2}$. The two excluded copies of $\S^3$ have zero surface measure in $\S^7$.

        Let $(e_i')_{i=1}^3$ and $(e_i'')_{i=1}^3$ be orthonormal bases of
        $T_\xi\S^3$ and $T_\eta\S^3$, respectively. Thus, in this system of coordinates, the seven tangent vectors are given by
        \begin{equation*}
            \begin{aligned}
                &w_i\coloneq(\cos\varphi\,e_i',0),\quad i=1,2,3,\\
                &w_{i+3}\coloneq(0,\sin\varphi\,e_i''),\quad i=1,2,3,\\
                \text{and}\quad&w_7\coloneq(-\sin\varphi\,\xi,\cos\varphi\,\eta).
            \end{aligned}
        \end{equation*}
        Since $e_i'\cdot\xi=e_i''\cdot\eta=0$, these vectors are mutually orthogonal. Moreover,
        \begin{equation*}
            |w_i|=\cos\varphi,\quad |w_{i+3}|=\sin\varphi,\quad\text{and}\quad |w_7|=1,\quad\text{for } i=1,2,3.
        \end{equation*}
        Hence
        \begin{equation} \label{eq::vol_element_sphere_theta}
            \d S_7(\theta)=\cos^3\varphi\sin^3\varphi\,\d \varphi\,\d S_3(\xi)\,\d S_3(\eta).
        \end{equation}
        In particular, using the change of variables $q\coloneq\sin^2\varphi$, we obtain
        \begin{equation}\label{eq::sphere_area_ratio}
            \frac{|\S^7|}{|\S^3|^2}
            =\int_0^{\frac{\pi}{2}}\cos^3\varphi\sin^3\varphi\,\d \varphi
            =\frac12\int_0^1 q(1-q)\,\d q=\frac1{12}.
        \end{equation}
		
		Applying the change of variables~\eqref{eq::change_var_theta} and using
		\eqref{eq::sphere_area_ratio} and~\eqref{eq::vol_element_sphere_theta}, we obtain
		\begin{equation} \label{eq::partial_sphere_coordinates}
			\begin{split}
				&\int_{\S^7}F(\theta)\,\d \omega_7(\theta) =\frac{|\S^3|^2}{|\S^7|}\int_0^{\frac{\pi}{2}}\cos^3\varphi\sin^3\varphi \int_{\S^3}\int_{\S^3}F(\cos\varphi\,\xi,\sin\varphi\,\eta) \,\d \omega_3(\eta)\,\d \omega_3(\xi)\,\d \varphi\\
				&\qquad=12 \int_0^{\frac{\pi}{2}}\cos^3\varphi\sin^3\varphi \int_{\S^3}\int_{\S^3}F(\cos\varphi\,\xi,\sin\varphi\,\eta) \,\d \omega_3(\eta)\,\d \omega_3(\xi)\,\d \varphi.
			\end{split}
		\end{equation}
		
        Let us now define
        \begin{equation} \label{eq::change_var_v}
            v\coloneq\Phi(\theta)=\cos^4\varphi-\sin^4\varphi
            =\cos(2\varphi)\in(-1,1).
        \end{equation}
        
        We observe that, since $\cos^2\varphi=\frac{1+v}{2}$ and $\sin^2\varphi=\frac{1-v}{2}$, we have $\Theta(v,\xi,\eta)=\theta$, and hence
        \begin{equation}
        	\Phi(\Theta(v,\xi,\eta)) = v.
        \end{equation}
        
        Moreover, 
        \begin{equation}
        	\d v=-4\sin\varphi\cos\varphi\,\d \varphi\quad\text{and}\quad 1-v^2=4\sin^2\varphi\cos^2\varphi,
        \end{equation}
        so that
        \begin{equation} \label{eq::vol_element_sphere_v}
            \cos^3\varphi\sin^3\varphi\,\d \varphi
            =-\frac{1-v^2}{16}\,\d v.
        \end{equation}
        
        Therefore, adopting the change of variables~\eqref{eq::change_var_v} and using~\eqref{eq::vol_element_sphere_v} in~\eqref{eq::partial_sphere_coordinates} gives~\eqref{eq::sphere_coordinates}, as desired.
    \end{proof}

    \subsection*{Integration over a ball}\label{sec::ball_coordinates}

    \begin{lemma}\label{lemma::quartic_sublevel_volume}
        Let $R>0$ and let $f:(0,R)\to[0,+\infty)$ be a measurable function. Then
        \begin{equation}\label{eq::quartic_sublevel_volume}
            \begin{split}
                &\big|\{x\in B_R\setminus\{0\}:|\Phi(x)|\leq f(|x|)|x|^4\}\big| =\frac{3|\S^7|}{2}\int_0^R\rho^7 \int_0^{\min\{1,f(\rho)\}}(1-v^2)\,\d v\,\d \rho\\
                &\qquad\leq\frac{3|\S^7|}{2}\int_0^R\rho^7 f(\rho)\,\d \rho.
            \end{split}
        \end{equation}
    \end{lemma}

    \begin{proof}
        For $x=\rho\theta\neq0$, by homogeneity, we have $\Phi(x)=\rho^4\Phi(\theta)$.
        Thus, using polar coordinates and Lemma~\ref{lemma::sphere_coordinates}, we infer that%~\eqref{eq::sphere_coordinates},
        \begin{equation*}
            \begin{split}
                &|\{x\in B_R\setminus\{0\}:|\Phi(x)|\leq f(|x|)|x|^4\}| =|\S^7|\int_0^R\rho^7 \int_{\S^7}\chi_{\{|\Phi(\theta)|\leq f(\rho)\}}\,\d \omega_7(\theta)\,\d \rho\\
                &\qquad=\frac{3|\S^7|}{4}\int_0^R\rho^7
                \int_{-1}^1\chi_{\{|v|\leq f(\rho)\}}(1-v^2)\,\d v\,\d \rho.
            \end{split}
        \end{equation*}
        Since $1-v^2$ is even, it follows that
        \begin{equation*}
            \int_{-1}^1\chi_{\{|v|\leq f(\rho)\}}(1-v^2)\,\d v =2\int_0^{\min\{1,f(\rho)\}}(1-v^2)\,\d v \leq 2f(\rho),
        \end{equation*}
        concluding the proof of~\eqref{eq::quartic_sublevel_volume}.
    \end{proof}

    \subsection*{Continuity of the spherical averages}

    \begin{lemma}\label{lemma::spherical_levels}
        For every $r>0$ and $d\in(0,1]$, we have
        \begin{equation*}
            \omega_7\bigl(\{\theta\in\S^7:\Phi(p_d+r\theta)\in\{0,d\}\}\bigr)=0.
        \end{equation*}
        In particular, $S$, $S_C$ and $M$ are continuous in $(r,d)$ on their respective domains.
    \end{lemma}

    \begin{proof}
        Given $\xi\in\S^7\cap p_d^\perp$, let us set
        \begin{equation*}
            f(\varphi)\coloneq\Phi\bigl(p_d+r(\cos\varphi\,p_d+\sin\varphi\,\xi)\bigr),\qquad \varphi\in[0,\pi].
        \end{equation*}
        We observe that $f$ is a trigonometric polynomial and
        \begin{equation*}
            f(0)=(1+r)^4\Phi(p_d)=(1+r)^4d>d>0.
        \end{equation*}
        Hence, neither $f$ nor $f-d$ vanishes identically, and each has only finitely many zeros in $[0,\pi]$.
        The first assertion now follows from~\eqref{eq::sphere_slicing} with $n=7$ and $e=p_d$, by setting $t=\cos\varphi$.

        Consequently, for almost every $\theta\in\S^7$, the integrands defining $S$, $S_C$ and $M$ are continuous at $(r,d)$. Since they are bounded in absolute value by $1$, the desired continuity follows from the Dominated Convergence Theorem.
    \end{proof}

    % ————————————————————————————————————————
    % Acknowledgments
    % ————————————————————————————————————————
    
    \section*{AI statement}    \label{sec::ai_statement}
    
    The original mathematical idea and the formulation of the problem are due to the authors. The proofs were developed by OpenAI's GPT-6.3 Astra model under the authors' supervision. The techniques employed to estimate the various contributions were devised by the model with the authors' guidance and active mathematical input. The writing and revision of the manuscript were carried out jointly by the authors and the model.
    
    The present work represents one of our first experiments with the use of artificial intelligence in the development of computer-assisted mathematical proofs.
    An interesting aspect of this experiment was the interaction between human mathematical intuition and the computational capabilities of the model. In particular, the model was able to develop intricate arguments and explain, at least in part, the motivation behind them. In turn, the authors were able to identify inaccuracies, suggest simplifications and redirect the investigation toward more effective strategies. This interaction ultimately led to the replacement of the original
    computer-assisted proof by an analytical argument. Symbolic computation
    in exact arithmetic was employed during the development of the proof
    to expand and verify several algebraic identities. All such computations
    can be carried out by hand. The proof is independent of the accompanying
    verification script, which is provided solely for the convenience of the reader.
    
    The authors take full responsibility for the mathematical content of the manuscript.

    \section*{Acknowledgments} \label{sec::acknowledgments}	
    
    MN is a member of the INDAM-GNAMPA, and was supported by Next Generation EU, PRIN 2022E9CF89.
    SD, EV, and RV are members of the Australian Mathematical Society (AustMS).
    SD and RV are supported by the Australian Research Council Future Fellowship FT230100333 ``New perspectives on non-local equations''.
    EV is supported by the Australian Laureate Fellowship FL190100081 ``Minimal surfaces, free boundaries and partial differential equations''.
    RV is supported by a Scholarship for International Research Fees at the University of Western Australia.

    % ————————————————————————————————————————
    % Bibliography
    % ————————————————————————————————————————

    \printbibliography

\end{document}